\documentclass[12pt, a4paper]{amsart}

\usepackage{amsmath,amssymb}

\usepackage[pdftex, pdfstartview=FitH,colorlinks=true,linkcolor=blue,
urlcolor=blue,citecolor=blue,pagebackref=true]{hyperref}

\usepackage[abbrev]{amsrefs}
\usepackage{graphicx}
\usepackage{cite}
\usepackage{amsmath}
\usepackage{graphicx}
\usepackage{mathtools}

\usepackage[francais, english]{babel}

\newtheorem {theo}{Theorem}[section]

\newtheorem {coro}[theo]{Corollary}
\newtheorem {prop}[theo]{Proposition}

\theoremstyle{definition}

\newtheorem {defi}[theo]{Definition}

\newtheorem{rema}[theo]{Remark}

\author{Mauro Ricci} 
\address{Dipartimento di Matematica, Universit\`a di Roma "Tor Vergata",
Via della Ricerca Scientifica 1, 00133 Roma}
\email{ricci@axp.mat.uniroma2.it}
\urladdr{ }
\author{L\'aszl\'o Zsid\'o} 
\address{Dipartimento di Matematica, Universit\`a di Roma "Tor Vergata",
Via della Ricerca Scientifica 1, 00133 Roma}
\email{zsido@axp.mat.uniroma2.it}
\urladdr{www.mat.uniroma2.it/~zsido/}
\title[Commutative multiplicative unitaries]{Commutative multiplicative unitaries versus covariant representations}

\AtBeginDocument{
   \def\MR#1{}
}

\begin{document}

\begin{abstract}
Let $H\neq\{ 0\}$ be a Hilbert space.

A unitary operator $W$ in $B(H\overline{\otimes}H)$ is said to be multiplicative if it
satisfies the pentagonal equation $W_{12}W_{13}W_{23}=W_{23}W_{12}\;\!$.
It is called commutative if $W_{13}$ commutes with $W_{23}\;\!$.

On the other hand, for $G$ a locally compact group, a covariant representation of
$C_0(G)$ on $H$ is a pair $(\pi\;\! ,U)$ with $\pi$ a faithful, non-degenerate $*$-representation
of $C_0(G)$ on $H$ and $U$ a strong operator continuous unitary representation of $G$
on $H$, such that $\pi\big( f( \cdot\;\! t)\big) =U_t \pi (f)\;\! U_t^*$ for all $f\in C_0(G)$ and $t\in G$.

In this paper, we establish an one-to-one correspondence between commutative
multiplicative unitaries on $H\overline{\otimes}H$ and triples $(G\;\! ,\pi\;\! ,U)$ with
$G$ a locally compact group and $(\pi\;\! ,U)$ a covariant representation of $C_0(G)$ on $H$,
up to the natural equivalence of two such triples $(G_1\;\! ,\pi_1\;\! ,U_1)\;\!$,
$(G_2\;\! ,\pi_2\;\! ,U_2)\;\!$, induced by a topological group isomorphism between $G_1$ and
$G_2\;\!$.

Our result extends an earlier result of S. Baaj and G. Skandalis, removing the separability
assumption on $H$.
\end{abstract}

\subjclass{46L89, 47B99, 22D12}
\keywords{multiplicative unitaries, commutative multiplicative unitaries, covariant representations of locally compact groups}
\maketitle
\setcounter{tocdepth}{1}
\tableofcontents 

\section{Introduction}

\subsection{Notations}
We shall use mostly the terminology of \cite{Sak} and \cite{SZ}. \\ In particular,
\begin{itemize}
\item $(\, \cdot\, |\, \cdot\, )$ will denote the inner product of a Hilbert space and it will
be assumed linear in the first variable and antilinear in the second variable;
\item $B(H)$ will denote the algebra of all bounded linear operators on the Hilbert space $H$;
for the zero operator and the identity the notations $0_H$ respectively $1_H$ will be used;
the $C^*$-subalgebra of $B(H)\;\!$, generated by some subset $S\subset B(H)\;\!$, will be denoted by $C^*(S)\;\!$;
the strong operator topology on $B(H)$ will be denoted by $so\;\!$, while the weak operator topology,
by $wo\;\!$;
\item $U(H)$ will denote the group of all unitary operators on the \\ Hilbert space $H$;
the topologies $so$ and $wo$ coincide on $U(H)\;\!$: this is consequence of the equality
\smallskip

\centerline{$\| (U-V)\;\! \xi\|^2=2\;\! {\rm Re}\;\! \big( (U-V)\;\! \xi \big| U \xi\big)$}
\smallskip

\noindent with $U ,V\!$ unitaries on $H\!$ and $\xi\in H$;
$U(H)\;\!$, endowed with the $so$ (or, equally, $wo$) topology, becomes a topological group;
\item a von Neumann algebra on a Hilbert space $H$ is a $*$-subalgebra $M$ of $B(H)\;\!$,
closed with respect to the strong operator topology (or, equivalently, weak operator topology)
and containing $1_H\;\!$; for $S\subset B(H)\;\!$, $R(S)$ will stay for the von Neumann algebra
on $H$, generated by $S\;\!$; if $S=S^*\subset B(H)$ then, according to the bicommutant theorem of
von Neumann, $R(S)$ is equal to the second commutant $S''$;
\item for $\xi\;\! ,\eta$ vectors in a Hilbert space $H$, $\omega_{\xi ,\eta}$ will denote the
vector functional $B(H)\ni x\longmapsto (x\;\! \xi\;\! |\;\! \eta )\;\!$;
\item a $W^*$-algebra is a $C^*$-algebra $M$, which is the dual of some \\ (unique) Banach
space, called its predual and denoted by $M_*\;\!$;
any von Neumann algebra is a $W^*$-algebra and any $W^*$-algebra is $*$-isomorphic
to a von Neumann algebra;
\item $1_M$ and $Z(M)$ will denote the unit and the centre of a $W^*$- \\ algebra $M$, respectively;
further, $\iota_M$ will stand for the identity operator $M\longrightarrow M$;
%
%
\item the $w$-{\it topology} on a $W^*$-algebra $M$ is the weak${}^*$topology, while
the $s$-{\it topology} on $M$ is the locally convex vector space topology generated by the family
of seminorms
\smallskip

\centerline{$p_{\varphi} (x):=\varphi (x^*x)^{1/2}\;\! ,\quad x\in M\;\! ,$}
\smallskip

\noindent where $\varphi$ runs over all normal positive forms on $M\;\! ;$
\item a {\it projection} $p$ belonging to a $W^*$-algebra $M$, is understood as a selfadjoint one
({\it i.e.} $p^*p=p$).
\end{itemize}
Additionally,
\begin{itemize}
\item for $\Omega$ a topological space, $C^b(\Omega )$ will denote the $C^*$-algebra of all bounded,
continuous complex functions on $\Omega\;\!$;
\item for $\Omega$ a locally compact topological space, $C_0(\Omega )$ will denote the $C^*$-subalgebra
of $C^b(\Omega )$ consisting of all functions vanishing at infinity;
\item for $\Omega$ a locally compact topological space, $C_c(\Omega )$ will denote the dense $*$-subalgebra
of $C_0(\Omega )$ consisting of all functions with compact support.
\end{itemize}

\subsection{Comments on previous results}
Let $G$ be a locally compact \\ group, endowed with a right Haar measure ${\rm d}t\;\!$.
The unitary operator $W_G : L^2(G)\overline{\otimes} L^2(G)\longrightarrow L^2(G)\overline{\otimes} L^2(G)\;\!$,
defined by
\begin{equation*}
(W_G(\zeta )(s\;\! ,t) =\zeta (st\;\! ,t)\;\! ,\quad \zeta\in L^2(G\times G ,{\rm d}s \times {\rm d}t )\equiv
L^2(G)\overline{\otimes} L^2(G)\;\! ,
\end{equation*}
(or, equally, its counterpart in the case of a left Haar measure on $G\;\!$)
encodes all informations concerning the locally compact group $G$ and
is an important tool in the duality theory of locally compact groups  \\
(see e.g. \cite{SVZ1}, \cite{SVZ2} and \cite{NT}).
It is a so-called commutative, multiplicative unitary:

\begin{defi}
Let $H$ be a non-zero (complex) Hilbert space, and let $\Sigma$ denote the flip operator
$H\overline{\otimes} H\longrightarrow H\overline{\otimes} H$, defined by $\Sigma (\xi\otimes \eta )=
\eta\otimes \xi\;\!$.
For each $W\in B(H\overline{\otimes} H)$ we define the operators $W_{12}\;\! ,W_{23}\;\! ,W_{13}$
on $H\overline{\otimes} H\overline{\otimes} H$ by
\begin{equation*}
\begin{split}
W_{12} :=\;& W \otimes 1_H\;\! , \\
W_{23} :=\;& 1_H \otimes W\;\! . \\
W_{13} :=\;& (\Sigma \otimes 1_H) W_{23} (\Sigma \otimes 1_H) \\
=\;& (1_H\otimes \Sigma ) W_{12} (1_H\otimes \Sigma )\;\! .
\end{split}
\end{equation*}

A unitary operator $W : H\overline{\otimes} H\longrightarrow H\overline{\otimes} H$ is called {\it multiplicative} if it
satisfies the {\it pentagon equation}
\begin{equation*}
W_{12}W_{13}W_{23} = W_{23}W_{12}\;\! .
\end{equation*}

Further, a multiplicative unitary $W\!$ on $H\overline{\otimes} H$ is called {\it commutative} if $W_{13}$ and
$W_{23}$ commute:
\begin{equation*}
W_{13}W_{23} = W_{23}W_{13}\;\! .
\end{equation*}
\end{defi}
\smallskip

General multiplicative unitaries were first considered and studied by S. Baaj and G. Skandalis in \cite{BS1}.
Let us list some basic facts concerning multiplicative unitaries.

If $W : H\overline{\otimes} H\longrightarrow H\overline{\otimes} H$ and
$V : K\overline{\otimes} K\longrightarrow K\overline{\otimes} K$ are multiplicative unitaries, then
their {\it tensor product}
\begin{equation*}
W\boxtimes V :  (H\overline{\otimes} K)\overline{\otimes} (H\overline{\otimes} K)\longrightarrow
(H\overline{\otimes} K)\overline{\otimes} (H\overline{\otimes} K)\;\! ,
\end{equation*}
defined by $W\boxtimes V := W_{13} V_{24} =V_{24} W_{13}\;\!$, is still a multiplicative unitary.
Moreover, if $W$ and $V$ are additionally commutative, then also $W\boxtimes V$ is commutative.

In particular, if $W : H\overline{\otimes} H\longrightarrow H\overline{\otimes} H$ is a multiplicative unitary
and $K$ is a non-zero Hilbert space, then $W\boxtimes 1_{K\overline{\otimes} K}$ is a multiplicative unitary.
Moreover, $W\boxtimes 1_{K\overline{\otimes} K}$ is commutative if $W$ is commutative.

Two multiplicative unitaries, $W$ on $H\overline{\otimes} H$ and $V$ on $K\overline{\otimes} K$, are called
{\it unitarily equivalent} if there exists a unitary $U : H\longrightarrow K$ such that
\begin{equation*}
(U\otimes U) W=V (U\otimes U)\;\! .
\end{equation*}
Commutativity is preserved by unitary equivalence.

By a striking result of S. Baaj and G. Skandalis (\cite{BS1}, Th{\'e}or{\`e}me 2.2), 
if $H$ is a separable Hilbert space, then any commutative multiplicative unitary $W$ on $H\overline{\otimes} H$
is unitarily equivalent with $W_G\boxtimes 1_{K\overline{\otimes} K}$ for some (uniquely determined,
up to topological group isomorphism and unitary equivalence)
locally compact group $G$ and Hilbert space $K$.
In a second paper (\cite{BS2}) they gave a simpler proof for this theorem.
The separability of $H$ is essential in both proofs, because direct integral decomposition of $H$ is used.
Their proofs consist in associating to $W$ canonically a locally compact group $G$ and a covariant pair
$(\pi ,U)$ of representations of $G$ on $H\;\!$:
\smallskip

\begin{defi}
Let $G$ be a locally compact group, and $H$ a non-zero (complex) Hilbert space.

A {\it covariant pair of representations of $G\!$ on $H$} is a pair $(\pi ,U)\;\!$, where
$\pi : C_0(G)\longrightarrow B(H)$ is a faithful, non-degenerate $*$-representation of the $C^*$-algebra
$C_0(G)$ (of all continuous complex functions on $G$, which vanish at infinity) on $H$,
and $U$ an $so$-continuous unitary representation $G\ni t\longmapsto U_t$  of $G$ on $H$, such that
the covariantness condition
\begin{equation}\label{cov}
\pi\big( f( \cdot\;\! t)\big) =U_t \pi (f)\;\! U_t^* \;\! ,\qquad f\in C_0(G)\;\! , t\in G
\end{equation}
is satisfied.

The {\it standard covariant pair $(\pi_G ,U_G)$ of representations of $G$} is on the Hilbert space $L^2(G)$
with respect to a right Haar measure ${\rm d}t\;\!$, and it is defined as follows: 
\begin{equation*}
\begin{split}
\pi_G(f)\;\! \xi :=\;&  f \xi\;\! ,\qquad f\in C_0(G)\;\! , \xi\in L^2(G)\;\! , \\
(U_G)_t\;\! \xi :=\;& \xi ( \cdot\;\! t)\;\! ,\qquad t\in G\;\! , \xi\in L^2(G)
\end{split}
\end{equation*}
($\pi_G(f)$ is the multiplication operator with $f$ on $L^2(G)\;\!$, while $(U_G)_t$ is the right
translation operator with $t$ on $L^2(G)$).
\end{defi}
\smallskip

Two covariant pairs $(\pi ,U)$ and $(\pi' ,U')$ of representations of a locally compact group $G$
on the Hilbert spaces $H$ and $H'$, respectively, are called {\it unitarily equivalent} if, for some
unitary $V : H\longrightarrow H'$, we have
\begin{equation*}
V \pi (f) = \pi'(f) V\text{ and }V U_t = U'_t V\;\! ,\qquad f\in C_0(G)\;\! , t\in G\;\! .
\end{equation*}

The {\it direct sum} of some family $\big( (\pi^{(\iota )} ,U^{(\iota )})\big)_{\iota\in I}$ of covariant pairs
of representations of a locally compact group $G$ on the Hilbert spaces $H_{\iota}\;\!$, $\iota\in I$,
respectively, is the covariant pair of representations of $G$ on the Hilbert space
$\bigoplus\limits_{\iota\in I} H_{\iota}\;\!$, conisting of the $*$-representation
\begin{equation*}
\bigoplus\limits_{\iota\in I} \pi^{(\iota )} : C_0(G)\ni f\longmapsto \bigoplus\limits_{\iota\in I} \pi^{(\iota )}(f)
\end{equation*}
and the unitary representation
\begin{equation*}
\bigoplus\limits_{\iota\in I} U^{(\iota )} : G\ni t\longmapsto \bigoplus\limits_{\iota\in I} U^{(\iota )}_t\;\! .
\end{equation*}
If all pairs $(\pi^{(\iota )} ,U^{(\iota )})$ are equal to the same covariant pair $(\pi ,U)$, 
then the pair $\big( \bigoplus\limits_{\iota\in I} \pi^{(\iota )}\;\! ,\bigoplus\limits_{\iota\in I} U^{(\iota )} \big)$
is called a {\it multiple of} $(\pi ,U)\;\!$. It is easy to verify that it is unitarily equivalent to the
covariant pair of representations of $G$ on $H\overline{\otimes} K$, with $K$ a Hilbert space
of dimension ${\rm card} (I)$, consisting of the $*$-representation
\begin{equation*}
\pi \otimes 1_K : C_0(G)\ni f \longmapsto \pi (f)\otimes 1_K
\end{equation*}
and the unitary representation
\begin{equation*}
U \otimes 1_K : G\ni t\longmapsto U_t\otimes 1_K\;\! .
\end{equation*}

By the classical Stone-von Neumann-Mackey Theorem (see e.g. \cite{Ros}, Theorem 3.1),
each covariant pair of representations of some locally compact group $G$ is unitarily equivalent
to a multiple of the standard covariant pair $(\pi_G ,U_G)\;\!$.

Thus actually Baaj and Skandalis have canonically associated to any commutative multiplicative unitary
$W$ on a separable Hilbert space a multiple of the standard covariant pair $(\pi_G ,U_G)$ of representations
of some locally compact group $G$.
Tracking backwards their association, they conclude that $W$ is unitarily equivalent with
$W_G\boxtimes 1_{K\overline{\otimes} K}$ for some Hilbert space $K$.


\subsection{The goals of this paper}
Given a non-zero (complex) Hilbert space $H$, we will establish a one-to-one correspondence
between the commutative multiplicative unitaries on $H\overline{\otimes} H$ and
covariant pairs of representations of locally compact groups (group $+$ representation pair)
on $H$,
\begin{itemize}
\item without any separability condition on $H$ and
\item without making use of the existence of Haar measures on locally compact groups.
\end{itemize}

In Section \ref{cov-multipl} we propose a natural way to associate to every covariant pair of representations
of some locally compact group, a commutative multiplicative unitary.
\smallskip

In Section \ref{multipl-cov} instead we pass through the same path as in Section \ref{cov-multipl}, but backwards,
obtaining a way to associate to each commutative multiplicative unitary a covariant pair of representations
of some locally compact group.
\smallskip

By the results of Section \ref{cov-multipl} and Section \ref{multipl-cov}, we formulate in Section \ref{concl}
a natural one-to-one correspondence between the covariant pairs of representations of locally compact groups
on a fixed non-zero (complex) Hilbert space $H$, and the commutative multiplicative unitaries on \\
$H\overline{\otimes} H$. We also discuss some features of the obtained correspondence. In particular, we reobtain
the result of Baaj and Skandalis without any separability assumption: each commutative multiplicative unitary
is unitarily equivalent to $W_G\boxtimes 1_{K\overline{\otimes} K}$ for some locally compact group $G$
and Hilbert space $K$.
\smallskip

\subsection{AI Statement}
By writing this paper no artificial intelligence was used, neither in the preparatory work, nor by the development and exposition of the arguments. The authors take full responsibility for the mathematical content of the paper.
\smallskip

\section{From covariant pairs of representations to commutative multiplicative unitaries}\label{cov-multipl}
\smallskip

In all this section $H$ will be a fixed non-zero (complex) Hilbert space.

The next result is surprising :

\begin{prop}\label{inv.cont}
For $G$ a locally compact group,  $\pi : C_c(G)\longrightarrow B(H)$ an injective, multiplicative map,
$t\in G$ and $(t_{\iota})_{\iota}$ a net in $G$, if
\begin{equation}\label{conv}
\pi\big( f(\;\! \cdot\; t_{\iota})\big) \xrightarrow{\;\; wo\;\;} \pi\big( f(\;\! \cdot\; t)\big)\text{ for every }f\in C_c(G)\;\! ,
\end{equation}
then we have the convergence $t_{\iota} \longrightarrow t$ in $G$.
\end{prop}

\begin{proof}
Assume the contrary! Then there exists an open meighbourhood $N_0$ of the neutral element of $G$
such that $t_{\iota}\notin t N_0\Longleftrightarrow t^{-1}t_{\iota}\notin N_o$ occurs frequently.
Then $(t_{\iota})_{t_{\iota}\notin t N_0}$ is a subnet of $(t_{\iota})_{\iota}\;\!$.

Let $N$ be an open meighbourhood of the neutral element of $G$ such that $N^{-1}N\subset N_0\;\!$,
and $f\in C_c(G)$ a non-zero function whose support is contained in $N$. Then
\begin{equation}\label{supp}
\begin{split}
{\rm supp}\big( f(\;\! \cdot\; t)\big) =\;& {\rm supp}(f)\;\! t^{-1}\subset N t^{-1} , \\
{\rm supp}\big( f(\;\! \cdot\; t_{\iota})\big) =\;& {\rm supp}(f)\;\! t_{\iota}^{-1}\subset N t_{\iota}^{-1}\text{ for
all }\iota\;\! ,
\end{split}
\end{equation}
so ${\rm supp}\big( f(\;\! \cdot\; t)\big) \cap {\rm supp}\big( f(\;\! \cdot\; t_{\iota})\big) =\emptyset$ for
$t_{\iota} \notin t N_0\;\!$.
Indeed, according to (\ref{supp}), the existence of some
$s\in {\rm supp}\big( f(\;\! \cdot\; t)\big) \cap {\rm supp}\big( f(\;\! \cdot\; t_{\iota})\big)$ would imply
$s =s_1^{} t^{-1} =s_2^{} t_{\iota}^{-1}$ with $s_1\;\! ,s_2\in N$, so we would have
\begin{equation*}
t^{-1}t_{\iota} =s_1^{-1} s_2\in N^{-1} N\subset N_0\Longleftrightarrow t_{\iota}\in t N_0\;\! .
\end{equation*}
Consequently,
\begin{equation}\label{prod.0}
f(\;\! \cdot\; t_{\iota}) f(\;\! \cdot\; t) =0\text{ for }t_{\iota} \notin t N_0\;\! .
\end{equation}

On the other hand, since $f\neq 0$ and $\pi$ is injective, we have 
\begin{equation*}
\pi \big( f(\;\! \cdot\; t)\big) \pi \big( f(\;\! \cdot\; t)\big) =\pi \big( f^2(\;\! \cdot\; t)\big) \neq 0\;\! ,
\end{equation*}
hence $\pi \big( f(\;\! \cdot\; t)\big) \big(\pi \big( f(\;\! \cdot\; t)\big) \xi\big) \neq 0$ for some $\xi\in H$.

Now, (\ref{conv}) implies that the net
$\Big( \pi \big( f(\;\! \cdot\; t_{\iota})\big) \big(\pi \big( f(\;\! \cdot\; t)\big) \xi\big) \Big)_{t_{\iota}\notin t N_0}$
is weakly convergent to $\pi \big( f(\;\! \cdot\; t)\big) \big(\pi \big( f(\;\! \cdot\; t)\big) \xi\big) \neq 0\;\!$,
what is not possible, because, according to (\ref{prod.0}), we have for every $\iota$ with $t_{\iota} \notin t N_0$
\medskip

\centerline{$\pi \big( f(\;\! \cdot\; t_{\iota})\big) \big(\pi \big( f(\;\! \cdot\; t)\big) \xi\big) =
\pi \big( f(\;\! \cdot\; t_{\iota}) f(\;\! \cdot\; t)\big) \xi =0\;\! .$}

\end{proof}

\begin{rema}
It is may be of some interest the following generalization of Proposition \ref{inv.cont} :
\smallskip

{\it Let $G$ be  topological group, $\mathcal{B}$ a basis for the topology of $G$, which is invariant under
the right translations, and $A$ the $*$-subalgebra of $C_b(G)$ consisting of all functions in $C_b(G)\;\!$, 
which vanish in the complement of some element of $\mathcal{B}$.
For $\pi : A\longrightarrow B(H)$ an injective, multiplicative map, $t\in G$ and $(t_{\iota})_{\iota}$ a net in $G$, if
\begin{equation*}
\pi\big( f(\;\! \cdot\; t_{\iota})\big) \xrightarrow{\;\; wo\;\;} \pi\big( f(\;\! \cdot\; t)\big)\text{ for every }f\in A\;\! ,
\end{equation*}
then we have the convergence $t_{\iota} \longrightarrow t$ in $G$.}
\smallskip

The proof is a word-for-word transcription of the proof of Proposition \ref{inv.cont}, by replacing the support
of a complex funcion $f$ on $G$ with the set $\{ t\in G ; f(t)\neq 0\}\;\!$, and using the following theorem
of L. Pontrjagin (see \cite{W}, footnote on page 15, or \cite{MZ}, Theorem 1.18 on page 29, where a
direct proof is given) :
\smallskip

{\it For any topological group $G$ and open neighbourhood N of its neutral element, there exists a
continuous function $f : G\longrightarrow [\;\!\! 0\;\!\! ,1\;\!\! ]$ which vanishes in the complement of $N$
and takes the value $1$ at the neutral element of $G$.}
\smallskip

In particular, the statement of Proposition \ref{inv.cont} holds true for each topological group $G$
if $C_c(G)$ is replaced by $C_b(G)\;\!$.
\end{rema}

We recall that the topologies $so$ and $wo$ coincide on $U(H)\;\!$.
Therefore the map $U\longmapsto U^*=U^{-1}$ is $so$-continuous on $U(H)$ and, consequently,
$U(H)\;\!$, endowed with the topology $so$, is a topological group.

\begin{coro}\label{unit.gr.}
For $G$ a locally compact group and $(\pi ,U)$ a covariant pair of representations of it on $H$,
the map
\begin{equation}\label{iso}
G\ni t\longmapsto U_t\in \{ U_{\! s}\;\! ; s\in G\}\subset U(H)
\end{equation}
is a bicontinuous group isomorphism, with the $so$-topology $($or, equally, the $wo$-topology$\;\! )$
on $\{ U_{\! s}\;\! ; s\in G\}\;\!$.
\end{coro}

\begin{proof}
By the covariantness condition (\ref{cov}), $U_{t_1}=U_{t_2}$ implies
\begin{equation*}
\pi\big( f( \cdot\;\! t_1)\big) =U_{t_1} \pi (f)\;\! U_{t_1}^* =U_{t_2} \pi (f)\;\! U_{t_2}^* =
\pi\big( f( \cdot\;\! t_2)\big) \;\! ,\qquad f\in C_0(G)\;\! .
\end{equation*}
Since $\pi$ is injective, we obtain that $ f( \cdot\;\! t_1) = f( \cdot\;\! t_2)$ for every $f\in C_0(G)$,
hence $t_1=t_2\;\!$.

Consequently, the map (\ref{iso}) is a group isomorphism. Its continuity is consequence of the
definition of the covariant pairs. For the continuity of its inverse, let $(t_{\iota})_{\iota}$ be a net
in $G$ such that $U_{t_{\iota}} \xrightarrow{\;\; so\;\;} U_t$ for some $t\in G$.
By the covariantness condition (\ref{cov}) we infer that
\begin{equation*}
\pi\big( f(\;\! \cdot\; t_{\iota})\big) =U_{t_{\iota}} \pi (f)\;\! U_{t_{\iota}}^* \xrightarrow{\;\; so\;\;}
U_{t} \pi (f)\;\! U_{t}^* = \pi\big( f(\;\! \cdot\; t)\big)
\end{equation*}
for every $f\in C_0(G)\;\!$. Applying now Proposition \ref{inv.cont}, we conclude that
$t_{\iota}\longrightarrow t\;\!$.

\end{proof}

The next result is probably known, but we have no reference for it :

\begin{prop}\label{from-pre}
Let $M ,N$ be $W^*$-algebras, one of them commutative.
For every bounded linear map $\Phi : N_*\longrightarrow M$ there exists a unique
$W\in N\overline{\otimes} M$ such that
\begin{equation*}
\psi \big( \Phi (\varphi )\big) =(\varphi \otimes \psi )(W)\;\! ,\qquad \varphi\in N_*\;\! ,\psi\in M_*\;\! .
\end{equation*}
Moreover, $\| W\| =\|\Phi \|\;\!$.
\end{prop}

\begin{proof}
Since one of the $W^*$-algebras $M ,N$ is commutative, the predual of $N\overline{\otimes} M$
can be identified with the projective tensor product $N_* \otimes_{\gamma} M_*$ of the preduals
$N_*$ and $M_*\;\!$: more precisely, $(N\overline{\otimes} M)_*$ is obtained by the completion of the
algebraic tensor product $N_* \otimes M_*$ with respect to the projective tensor product norm
$\gamma$ (see \cite{Sak}, Proposition 1.22.12 or \cite{Zs}, Lemma III.2.2).

Since the function $N_*\times M_*\ni (\varphi\;\! ,\psi )\longmapsto \psi \big( \Phi (\varphi )\big)\in \mathbb{C}$
is bilinear, there exists a well defined linear functional $F : N_*\otimes M_*\longrightarrow \mathbb{C}$ satisfying
\begin{equation*}
F (\varphi \otimes \psi ) =\psi \big( \Phi (\varphi )\big)\;\! ,\qquad \varphi\in N_*\;\! ,\psi\in M_*\;\! .
\end{equation*}
Now, for each $\omega\in N_*\otimes M_*\;\!$, if $\omega =\sum\limits_{j=1}^n\varphi_j\otimes \psi_j\;\!$, then

\centerline{$\displaystyle |F(\omega )| =\Big| \sum\limits_{j=1}^n \psi_j \big( \Phi (\varphi_j )\big) \Big|
\leq \|\Phi \| \sum\limits_{j=1}^n \|\varphi_j\|\;\! \|\psi_j\|\;\! ,$}

\noindent hence
$\displaystyle |F(\omega )| \leq \|\Phi \|\;\! \inf\! \Big\{ \sum\limits_{j=1}^n \|\varphi_j\|\;\! \|\psi_j\| ;
\omega =\sum\limits_{j=1}^n\varphi_j\otimes \psi_j \Big\} =\|\Phi \|\;\! \gamma (\omega )\;\!$.
Consequently, $F$ extends to a bounded linear functional of norm $\leq \|\Phi \|$ on
$N_* \otimes_{\gamma} M_*\equiv (N\overline{\otimes} M)_*\;\!$.

We conclude that there is a unique $W\in \big( (N\overline{\otimes} M)_*\big)^*=
N\overline{\otimes} M$ such that $(\varphi \otimes \psi )(W) =F (\varphi \otimes \psi )=\psi \big( \Phi (\varphi )\big)$
for all $\varphi\in N_*$ and $\psi\in M_*\;\!$, and $\| W\|\leq \|\Phi\|\;\!$.
Since $\gamma$ is a cross-norm, we have also the converse inequality $\|\Phi\|\leq \| W\|\;\!$:
\begin{equation*}
\|\Phi\| =\sup\limits_{\|\varphi \|\leq 1 ,\;\!\|\psi \|\leq 1} \big|\psi \big( \Phi (\varphi )\big)\big| =
\sup\limits_{\|\varphi \|\leq 1 ,\;\!\|\psi \|\leq 1} \big| (\varphi \otimes \psi )(W)\big| \leq \| W\|\;\! .
\end{equation*}
\end{proof}

Let $(\pi ,U)$ be a covariant pair of representations of a locally compact group $G$ on $H$.
For each $\varphi\in B(H)_*$ we denote by $\varphi (U)$ the function
$G\ni t\longmapsto \varphi (U_t)\in\mathbb{C}\;\!$. Basic properties of this function:

\begin{prop}\label{varphi(U)}
Let $(\pi ,U)$ be a covariant pair of representations of a locally compact group $G$ on $H$.
Then
\begin{itemize}
\item[(i)] $\varphi (U)\in C_0(G)$ for every $\varphi\in B(H)_*\;\!$.
\item[(ii)] $C^*\big( \{ \varphi (U) ; \varphi\in B(H)_*\} \big) =C_0(G)\;\!$.
\item[(iii)] $U_t \pi\big( \varphi (U)\big) =\pi\big( \varphi (\;\! \cdot\;\! U_t)(U)\big) U_t$ for every
$\varphi\in B(H)_*$ and $t\in G$.
\end{itemize}
\end{prop}

\begin{proof}
For (i) :
For $f ,g\in C_c(G)$ and $\xi ,\eta\in H$, the function
\begin{equation*}
\begin{split}
G\ni t\longmapsto\;& \big( U_t \pi (f)\xi\;\! \big|\;\! \pi (g)\eta \big) =
\big( \pi (\overline{g}) \big( U_t \pi (f) U_t^*\big) U_t \xi\;\! \big|\;\! \eta \big) = \\
& \big( \pi \big( \overline{g}\;\! f(\;\!\cdot\;\! t) \big) U_t \xi;\! \big|\;\! \eta \big)
\end{split}
\end{equation*}
is continuous and of compact support, because
\smallskip

\centerline{$\overline{g}\;\! f(\;\!\cdot\;\! t) =0$ for $t\notin {\rm supp}(g)^{-1} {\rm supp}(f)\;\! .$}
\smallskip

Since $\pi$ is non-degenerate, $H$ is the closed linear span of $\pi\big( C_c(G)\big) H$.
It follows that $G\ni t\longmapsto \omega_{\xi ,\eta}(U_t) =( U_t\;\! \xi\;\! |\;\! \eta )$ belongs to
$C_0(G)$ for all $\xi ,\eta\in H$.
\smallskip

Finally, since $B(H)_*$ is the norm-closed linear span of the set of all $\omega_{\xi ,\;\! \eta}$
with $\xi ,\eta \in H$, we conclude that $G\ni t\longmapsto \varphi (U_t)$ belongs to $C_0(G)$
for all $\varphi\in B(H)_*\;\!$.
\smallskip

For (ii) :
$\{ \varphi (U) ; \varphi\in B(H)_*\}$ separates the points of $G\;\!$:
According to Corollary \ref{unit.gr.}, for $t\neq s$ in $G$ we have $U_t\neq U_s\;\!$, hence
there is some $\varphi\in B(H)_*$ such that $\varphi (U)(t)=\varphi (U_t)\neq \varphi (U_s)=\varphi (U)(s)\;\!$.

Further, since the unitaries on $H$ are non-zero, for each $t\in G$ there exists some $\varphi\in B(H)_*$
such that $\varphi (U)(t)=\varphi (U_t)\neq 0\;\!$.

Applying now the Stone-Weierstrass theorem (see e.g. \cite{Con}, Corollary V.8.3 or \cite{Ped},
Corollary 4.3.5), we deduce that the $C^*$-algebra generated by $\{ \varphi (U) ; \varphi\in B(H)_*\}$
is the whole $C_0(G)\;\!$.
\smallskip

For (iii) :
Let us denote, for convenience, $\varphi (\;\! \cdot\;\! U_t)(U)$ by $f$. Thus
\begin{equation}\label{f1}
f = \varphi (\;\! \cdot\;\! U_t)(U) = \Big( G\ni s\longmapsto \varphi (U_s U_t)=\varphi (U_{st}) \Big) ,
\end{equation}
\begin{equation}\label{f2}
\hspace{7.5 mm} f(\;\!\cdot\;\! t^{-1}) = \Big( G\ni s\longmapsto \varphi (U_s) \Big) =\varphi (U)\;\! ,
\end{equation}
and we deduce
\begin{equation*}
U_t \pi\big( \varphi (U)\big) \overset{\rm (\ref{f2})}{=} U_t \pi \big( f(\;\!\cdot\;\! t^{-1})\big)
\overset{\rm (\ref{cov})}{=} \pi (f) U_t \overset{\rm (\ref{f1})}{=} \pi\big( \varphi (\;\! \cdot\;\! U_t)(U)\big) U_t\;\! .
\end{equation*}
\end{proof}

The next theorem is the first main result of the paper :

\begin{theo}\label{1.main}
If $G$ is a locally compact group, and $(\pi ,U)$ a covariant pair of representations of it on $H$,
then there exists a unique
\medskip

\centerline{$W_{G ,\pi ,U}\in B(H\overline{\otimes} H)\equiv  B(H) \overline{\otimes} B(H)$}

\noindent such that
\begin{equation}\label{def.W1}
(\varphi \otimes \psi )(W_{G ,\pi ,U}) =\psi \big( \pi \big( \varphi (U)\big) \big) ,\qquad \varphi ,\psi\in
B(H)_*\;\! ,
\end{equation}
or, equivalently,
\begin{equation}\label{def.W2}
(\varphi \otimes \iota_{B(H)} )(W_{G ,\pi ,U}) = \pi \big( \varphi (U)\big) ,\qquad \varphi \in
B(H)_*\;\! .
\end{equation}
$W_{G ,\pi ,U}$ is a commutative multiplicative unitary and it belongs to
\smallskip

\centerline{$R\big(\{ U_t ; t\in G\}\big)\;\!  \overline{\otimes}\;\! R\big( \pi \big( C_0(G)\big) \big) =
\{ U_t ; t\in G\}''\;\! \overline{\otimes}\;\! \pi \big( C_0(G)\big)''\;\! .$}
\smallskip

\noindent We can regain $G$ and $(\pi ,U)$ from $W_{G ,\pi ,U}$ as follows$\;\! :$
\begin{itemize}
\item[(1)] $G$ is homeomorphic to the Gelfand spectrum of the commutative $C^*$-algebra
\begin{equation*}
\quad
\begin{split}
C^*(W_{G ,\pi ,U}) :=\;& C^*\big( \{ (\varphi  \otimes \iota_{B(H)})(W_{G ,\pi ,U}) ; \varphi\in B(H)_*\} \big) \\
=\;& \pi \big( C_0(G)\big)
\end{split}
\end{equation*}
via the homeomorphism $G\ni t\longmapsto \chi_{\substack{{}\\ t}}\;\!$, where $\chi_{\substack{{}\\ t}}$
is the character
\begin{equation*}
\quad
C^*(W_{G ,\pi ,U}) =\pi \big( C_0(G)\big)\ni \pi (f)\longmapsto f(t)\in \mathbb{C}\;\! .
\end{equation*}
\item[(2)] Identifying the Gelfand spectrum of $C^*(W_{G ,\pi ,U})$ with $G$,
$\pi$ is the inverse of the Gelfand representation of $C^*(W_{G ,\pi ,U})\;\!$.
\item[(3)] For $t\in G\;\!$, 
the unitary $U_t$ is defined by the equalities
\begin{equation*}
\qquad\quad
\varphi (U_t) = \big(\varphi (U) \big) (t) =
\chi_{\substack{{}\\ t}} \big( (\varphi \otimes \iota_{B(H)} )(W_{G ,\pi ,U}) \big) ,\qquad \varphi\in B(H)_*\;\! .
\end{equation*}
\item[(4)] $\{ U_t ; t\in G\}$ is a subgroup of the topological group $U(H)$ and the group structure
of $G$ is defined by requiring that $G\ni t\longmapsto U_t$ be a group isomorphism.
Thus, for $s\;\! ,t\in G$, the product $s t\in G$ is defined by $U_{s t}=U_s U_t\;\!$, that is by
\begin{equation*}
\qquad
\begin{split}
\varphi (U_{s t}) =\;& \big( \varphi (U_s\;\!\cdot\;\! ) \big) (U_t)
=\chi_{\substack{{}\\ t}} \big( (\varphi  (U_s\;\!\cdot\;\! ) \otimes \iota_{B(H)} )(W_{G ,\pi ,U}) \big) \\
=\;& \chi_{\substack{{}\\ t}}\big( (\varphi \otimes \iota_{B(H)} ) \big( (U_s \otimes 1_H) W_{G ,\pi ,U} \big) \big) ,
\qquad \varphi\in B(H)_*\;\! .
\end{split}
\end{equation*}
\end{itemize}
\end{theo}

\begin{proof}
Applying Proposition \ref{from-pre} with
\smallskip

\centerline{$N=R\big(\{ U_t ; t\in G\}\big)$, $M=R\big( \pi \big( C_0(G)\big) \big)$}
\smallskip

\noindent and $\Phi : N_*\ni \varphi \longmapsto \pi \big( \varphi (U)\big)\in M\subset B(H)\;\!$,
we deduce the existence of a unique
$W_{G ,\pi ,U}\in R\big(\{ U_t ; t\in G\}\big)\;\!  \overline{\otimes}\;\! R\big( \pi \big( C_0(G)\big) \big)$
satisfying
\smallskip

\centerline{$(\varphi \otimes \psi )(W_{G ,\pi ,U}) =\psi \big( \pi \big( \varphi (U)\big) \big) ,\qquad
\varphi \in N_*\;\! ,\psi\in M_*\;\! .$}
\smallskip

\noindent Since $N_*=\{ \varphi \lceil_{N} ; \varphi\in B(H)_*\}$ and
$M_*=\{ \psi \lceil_{M} ; \psi\in B(H)_*\}\;\!$, also (\ref{def.W1}) is satisfied.
Equivalently, $W_{G ,\pi ,U}$ is defined by
\begin{equation}\label{def.sp.W}
\begin{split}
\big( W_{G ,\pi ,U} (\xi \otimes \eta )\;\! \big|\;\! \xi' \otimes \eta' \big)
=\;& (\omega_{\xi ,\xi'}\otimes \omega_{\eta ,\eta'})(W_{G ,\pi ,U}) \\
=\;& \omega_{\eta ,\eta'} \big( \pi \big( \omega_{\xi ,\xi'} (U)\big) \big) \\
=\;& \big( \pi \big(  \omega_{\xi ,\xi'} (U)\big) \eta\;\! \big|\;\! \eta' \big) ,
\end{split}
\end{equation}
required for all $\xi ,\eta ,\xi' ,\eta'\in H$.
(\ref{def.sp.W}) implies clearly :
\begin{equation}\label{def.sp.W*}
\big( W_{G ,\pi ,U}^* (\xi \otimes \eta )\;\! \big|\;\! \xi' \otimes \eta' \big)
=\big( \pi \big(\;\! \overline{\omega_{\xi' ,\xi} (U)}\;\! \big) \eta\;\! \big|\;\! \eta' \big) ,\quad
\xi ,\eta ,\xi' ,\eta'\in H .
\end{equation}

To prove that $W_{G ,\pi ,U}^*W_{G ,\pi ,U}=1_{H \overline{\otimes} H}\;\!$, let $\xi ,\eta ,\xi' ,\eta' \in H$
be arbitrary.

Choosing an orthonormal basis $(\xi_{\iota})_{\iota}$ and applying repeatedly the
Parseval identity, we deduce :
\medskip

\noindent\hspace{16 mm}$\big( W_{G ,\pi ,U}^*W_{G ,\pi ,U} (\xi \otimes \eta )\;\! \big|\;\! \xi' \otimes \eta' \big)$
\smallskip

\noindent\hspace{11.56 mm}$=\big( W_{G ,\pi ,U}^*\Big( \sum\limits_{\iota ,\iota'}
\big( W_{G ,\pi ,U} (\xi \otimes \eta )\;\! \big|\;\! \xi_{\iota} \otimes \xi_{\iota'} \big) (\xi_{\iota} \otimes \xi_{\iota'}) \Big)
\big|\;\! \xi' \otimes \eta' \big)$
\smallskip

\noindent\hspace{11.56 mm}$\displaystyle =\sum\limits_{\iota ,\iota'}
\big( W_{G ,\pi ,U} (\xi \otimes \eta )\;\! \big|\;\! \xi_{\iota} \otimes \xi_{\iota'} \big)
\big( W_{G ,\pi ,U}^* (\xi_{\iota} \otimes \xi_{\iota'} )\;\! \big|\;\! \xi' \otimes \eta' \big)$
\smallskip

\noindent\hspace{11.56 mm}$\displaystyle =
\sum\limits_{\iota ,\iota'} \big( W_{G ,\pi ,U} (\xi \otimes \eta )\;\! \big|\;\! \xi_{\iota} \otimes \xi_{\iota'} \big)
\overline{\big( W_{G ,\pi ,U} (\xi' \otimes \eta' )\;\! \big|\;\! \xi_{\iota} \otimes \xi_{\iota'} \big)}$
\smallskip

\noindent\hspace{10.8 mm}$\displaystyle \overset{\rm (\ref{def.sp.W})}{=} \sum\limits_{\iota ,\iota'}
\big( \pi \big(  \omega_{\xi ,\xi_{\iota}} (U)\big) \eta\;\! \big|\;\! \xi_{\iota'} \big)
\overline{ \big( \pi \big(  \omega_{\xi ',\xi_{\iota}} (U)\big) \eta'\;\! \big|\;\! \xi_{\iota'} \big)}$
\smallskip

\noindent\hspace{11.56 mm}$\displaystyle =
\sum\limits_{\iota} \big( \pi \big(  \omega_{\xi ,\xi_{\iota}} (U)\big) \eta\;\! \big|\;\!
\pi \big(  \omega_{\xi' ,\xi_{\iota}} (U)\big) \eta' \big)$
\smallskip

\noindent\hspace{11.56 mm}$\displaystyle =
\big( \pi \Big( \sum\limits_{\iota} \overline{\omega_{\xi' ,\xi_{\iota}} (U)}\;\! \omega_{\xi ,\xi_{\iota}} (U)\Big)
\eta\;\! \big|\;\! \eta' \big) .$
\smallskip

\noindent Since
$\displaystyle \sum\limits_{\iota} \overline{\omega_{\xi' ,\xi_{\iota}} (U)}\;\! \omega_{\xi ,\xi_{\iota}} (U)$
is the constant function

\centerline{$G\ni t\longmapsto \sum\limits_{\iota} \overline{ (U_t\xi'\;\! |\;\! \xi_{\iota})} (U_t\xi\;\! |\;\! \xi_{\iota}) =
(U_t\xi\;\! |\;\! U_t\xi' ) =(\xi\;\! |\;\! \xi' )\;\! ,$}

\noindent we have $\displaystyle \pi \Big( \sum\limits_{\iota}
\overline{\omega_{\xi' ,\xi_{\iota}} (U)}\;\! \omega_{\xi ,\xi_{\iota}} (U)\Big) \eta =(\xi\;\! |\;\! \xi' )\;\! \eta$
and consequently

\centerline{$\displaystyle \big( W_{G ,\pi ,U}^*W_{G ,\pi ,U} (\xi \otimes \eta )\;\! \big|\;\! \xi' \otimes \eta' \big) =
(\xi\;\! |\;\! \xi' )\;\! (\eta\;\! |\;\! \eta' ) =(\xi \otimes \eta\;\! |\;\! \xi' \otimes \eta' )\;\! .$}
\bigskip

The proof of $W_{G ,\pi ,U}\;\! W_{G ,\pi ,U}^*=1_{H \overline{\otimes} H}$ is completely similar,
we have just to use (\ref{def.sp.W*}) instead of (\ref{def.sp.W}). Thus $W_{G ,\pi ,U}$ is unitary.
\smallskip

Let us point out an important property of $W_{G ,\pi ,U}\;\!$, a reformulation of Proposition \ref{varphi(U)} (iii)
in terms of $W_{G ,\pi ,U}\;\!$:
\begin{equation}\label{switch} 
W_{G ,\pi ,U} (U_t\otimes U_t) =(1_H\otimes U_t)\;\! W_{G ,\pi ,U}\;\! ,\qquad t\in G . 
\end{equation}
It will be used to prove that $W_{G ,\pi ,U}$ is actually a multiplicative unitary.

For (\ref{switch}), let $\varphi\;\! ,\psi\in B(H)_*$ be arbitrary. Then
\begin{equation*}
\begin{split}
(\varphi \otimes \psi )\big( W_{G ,\pi ,U} (U_t\otimes U_t)\big)
=\;& \big( \varphi (\;\!\cdot\;\! U_t) \otimes \psi (\;\!\cdot\;\! U_t)\big) (W_{G ,\pi ,U}) \\
=\;& \psi (\;\!\cdot\;\! U_t) \Big( \pi \big( \varphi (\;\!\cdot\;\! U_t) (U)\big) \Big) \\
=\;& \psi \Big( \pi \big( \varphi (\;\!\cdot\;\! U_t) (U)\big) U_t \Big)
\end{split}
\end{equation*}
and, using Proposition \ref{varphi(U)} (iii), we obtain
\begin{equation*}
\begin{split}
(\varphi \otimes \psi )\big( W_{G ,\pi ,U} (U_t\otimes U_t)\big)
=\;& \psi \Big( U_t \pi \big( \varphi (U)\big) \Big) =\psi (U_t\;\!\cdot\;\! ) \Big( \pi \big( \varphi (U)\big) \Big) \\
=\;& \big( \varphi \otimes \psi (U_t\;\!\cdot\;\! ) \big) (W_{G ,\pi ,U}) \\
=\;& (\varphi \otimes \psi )\big( (1_H\otimes U_t) W_{G ,\pi ,U} \big) .
\end{split}
\end{equation*}

For the proof that $W_{G ,\pi ,U}$ is a multiplicative unitary, let $\varphi\;\! ,\psi\;\! ,\theta\in B(H)_*$ be arbitrary.

We start with noticing that (\ref{switch}) implies
\begin{equation}\label{switch2}
\Big( (\varphi \otimes \psi )\big( W_{G ,\pi ,U}^*(1_H\otimes\;\!\cdot\;\! )\;\! W_{G ,\pi ,U}\big) \Big) (U)
=\varphi (U)\;\! \psi (U)\;\! .
\end{equation}
Indeed, the left-hand side and the right-hand side of (\ref{switch2}) at $t\in G$ are
$(\varphi \otimes \psi )\big( W_{G ,\pi ,U}^*(1_H\otimes U_t )\;\! W_{G ,\pi ,U}\big)$ and
$\varphi (U_t)\;\! \psi (U_t) = (\varphi \otimes \psi ) (U_t\otimes U_t)\;\!$, respectively,
and $W_{G ,\pi ,U}^*(1_H\otimes U_t )\;\! W_{G ,\pi ,U}=U_t\otimes U_t$ by (\ref{switch}).

Next,
\begin{equation}\label{left}
\begin{split}
&\theta \Big( \pi \Big(
\big( (\varphi \otimes \psi )\big( W_{G ,\pi ,U}^*(1_H\otimes\;\!\cdot\;\! ) W_{G ,\pi ,U}\big) \big) (U) \Big) \Big) \\
=\;& (\varphi \otimes \psi \otimes \theta )\big( (W_{G ,\pi ,U})_{12}^* (W_{G ,\pi ,U})_{23} (W_{G ,\pi ,U})_{12} \big) .
\end{split}
\end{equation}
Indeed, using the identity
\medskip

\centerline{$\Big( \Big( (\varphi \otimes \psi )\big( W_{G ,\pi ,U}^*(1_H\otimes\;\!\cdot\;\! )\;\! W_{G ,\pi ,U}\big) \Big)
\otimes \theta \Big)(X)$}
\smallskip

\hspace{1.45 cm}$= (\varphi \otimes \psi \otimes \theta )\big( (W_{G ,\pi ,U})_{12}^* (1_H\otimes X)
(W_{G ,\pi ,U})_{12} \big) ,$
\smallskip

\noindent valid for every $X\in B(H)\overline{\otimes}B(H)\;\!$, we deduce
\medskip

\hspace{1.6 cm}$\theta \Big( \pi \Big(
\big( (\varphi \otimes \psi )\big( W_{G ,\pi ,U}^*(1_H\otimes\;\!\cdot\;\! )\;\! W_{G ,\pi ,U}\big) \big) (U) \Big) \Big)$
\smallskip

\hspace{1 cm}$\overset{\rm (\ref{def.W1})}{=}
\Big( \Big( (\varphi \otimes \psi )\big( W_{G ,\pi ,U}^*(1_H\otimes\;\!\cdot\;\! )\;\! W_{G ,\pi ,U}\big) \Big)
\otimes \theta \Big)(W_{G ,\pi ,U})$
\smallskip

\hspace{1.05 cm}$= (\varphi \otimes \psi \otimes \theta )
\big( (W_{G ,\pi ,U})_{12}^* (W_{G ,\pi ,U})_{23} (W_{G ,\pi ,U})_{12} \big) .$
\medskip

On the other hand,
\begin{equation}\label{right}
\theta \Big( \pi \big( \varphi (U)\;\! \psi (U)\big) \Big) =(\varphi \otimes \psi \otimes \theta )\big( (W_{G ,\pi ,U})_{13}
(W_{G ,\pi ,U})_{23} \big) .
\end{equation}

Indeed, using that
\smallskip

\centerline{$(\varphi \otimes \iota_{B(H)})(X)\;\! (\psi \otimes \iota_{B(H)})(Y) =
(\varphi \otimes \psi \otimes \iota_{B(H)})(X_{13}\;\! Y_{23})$}
\smallskip

\noindent holds true for every $X ,Y\in B(H)\overline{\otimes}B(H)\;\!$, we deduce
\smallskip

\hspace{1 mm}$\theta \Big( \pi \big( \varphi (U)\;\! \psi (U)\big) \Big) \overset{\rm (\ref{def.W2})}{=}
\theta \big( (\varphi \otimes \iota_{B(H)})(W_{G ,\pi ,U})\;\! (\psi \otimes \iota_{B(H)})(W_{G ,\pi ,U}) \big)$
\smallskip

\hspace{34.5 mm}$=(\varphi \otimes \psi \otimes \theta )\big( (W_{G ,\pi ,U})_{13} (W_{G ,\pi ,U})_{23} \big) .$
\medskip

Now, (\ref{left}), (\ref{right}) and (\ref{switch2}) imply the equality
\smallskip

\centerline{$(\varphi \otimes \psi \otimes \theta )
\big( (W_{G ,\pi ,U})_{12}^* (W_{G ,\pi ,U})_{23} (W_{G ,\pi ,U})_{12} \big)$}
\smallskip

\hspace{1.4 cm}$= (\varphi \otimes \psi \otimes \theta ) \big( (W_{G ,\pi ,U})_{13} (W_{G ,\pi ,U})_{23} \big)$
\smallskip

\noindent and, since $\varphi\;\! ,\psi\;\! ,\theta\in B(H)_*$ are arbitrary, we conclude that
\smallskip

\centerline{$(W_{G ,\pi ,U})_{12}^* (W_{G ,\pi ,U})_{23} (W_{G ,\pi ,U})_{12}
=(W_{G ,\pi ,U})_{13} (W_{G ,\pi ,U})_{23}$}
\smallskip

\noindent what is exactly the pentagon equation for $W_{G ,\pi ,U}\;\!$. Thus $W_{G ,\pi ,U}$ is a
multiplicative unitary.
\smallskip

Since $W_{G ,\pi ,U}\in R\big(\{ U_t ; t\in G\}\big)\;\!  \overline{\otimes}\;\! R\big( \pi \big( C_0(G)\big) \big)$
and $R\big( \pi \big( C_0(G)\big) \big)$ is a commutative von Neumann algebra, $(W_{G ,\pi ,U})_{13}$
and $(W_{G ,\pi ,U})_{23}$ commute, so $W_{G ,\pi ,U}$ is a commutative multiplicative unitary.
\smallskip

For (1) : 
Using
\begin{equation*}
\begin{split}
C^*(W_{G ,\pi ,U}) :=\;& C^*\big( \{ (\varphi  \otimes \iota_{B(H)})(W_{G ,\pi ,U}) ; \varphi\in B(H)_*\} \big) \\
\overset{\rm (\ref{def.W2})}{=}\;& C^*\big( \big\{ \pi \big( \varphi (U)\big) ; \varphi\in B(H)_*\big\} \big) \\
=\;& \pi \big( C^*\big( \{ \varphi (U) ; \varphi\in B(H)_*\} \big) \big)
\end{split}
\end{equation*}
and Proposition \ref{varphi(U)} (ii), we infer that $C^*(W_{G ,\pi ,U}) =\pi\big( C_0(G)\big)$.
Since $\pi$ is faithful, it induces a homeomorphism between the Gelfand spectra of $C^*(W_{G ,\pi ,U})$
and $C_0(G)\;\!$, the latter being the set of the evaluation functionals at the points of $G$.
\smallskip

For (2) : Identifying each $t\in G$ with the character $\chi_{\substack{{}\\ t}}$ of $C^*(W_{G ,\pi ,U})\;\!$,
the Gelfand representation of $C^*(W_{G ,\pi ,U})$ is
\smallskip
 
\centerline{$C^*(W_{G ,\pi ,U}) =\pi\big( C_0(G)\big)\ni \pi (f)\longmapsto f\in C_0(G)\;\! .$}
\medskip

For (3) : Since $(\varphi \otimes \iota_{B(H)} )(W_{G ,\pi ,U}) \overset{\rm (\ref{def.W2})}{=}
\pi \big( \varphi (U) \big)$, we have for every $t\in G$
\smallskip

\centerline{$\chi_{\substack{{}\\ t}} \big( (\varphi \otimes \iota_{B(H)} )(W_{G ,\pi ,U}) \big)
=\chi_{\substack{{}\\ t}} \big( \pi \big( \varphi (U) \big) \big) =\big( \varphi (U) \big) (t)
= \varphi (U_t)\;\! .$}
\medskip

%

Finally, (4) is consequence of Corollary \ref{unit.gr.} and the above (3).

\end{proof}

\begin{rema}
Using the commutative multiplicative unitary $W_{G ,\pi ,U}$ associated to a covariant pair of
representations $(\pi ,U)$ of a locally compact group $G$ on $H$, the following completion of
Proposition \ref{varphi(U)} can be proved :

{\it \begin{itemize}
\item[(iv)] $\{ \varphi (U) ; \varphi\in B(H)_*\}$ is stable under pointwise multiplication, \\
hence it is a subalgebra of $C_0(G)\;\!$.
\end{itemize}}
\noindent Indeed, for any $\varphi\;\! ,\psi\in B(H)_*\;\!$, considering
\medskip

\centerline{$\theta :=(\varphi \otimes \psi ) \big( W_{G ,\pi ,U}^* (1_H\otimes\;\!\cdot\;\! )\;\! W_{G ,\pi ,U}\big)
\in B(H)_*\;\! ,$}
\smallskip

\noindent we have for every $t\in G$
\begin{equation*}
\begin{split}
\theta (U)(t) =\;& \theta (U_t) =(\varphi \otimes \psi ) \big( W_{G ,\pi ,U}^* (1_H\otimes U_t)\;\! W_{G ,\pi ,U}\big) \\
\overset{\rm (\ref{switch})}{=}& (\varphi \otimes \psi ) (U_t\otimes U_t) =\varphi (U_t)\;\! \psi (U_t)
=\big( \varphi (U)\;\! \psi (U)\big) (t)\;\! ,
\end{split}
\end{equation*}
hence $\varphi (U)\;\! \psi (U) =\theta (U)\;\!$.
\end{rema}
\smallskip

The commutative multiplicative unitary associated to a multiple of a covariant pair $(\pi ,U)$ of representations
of a locally compact group $G$ is related to  $W_{G ,\pi ,U}$ in a simple way :

\begin{prop}\label{mult)}
Let $(\pi ,U)$ be a covariant pair of representations of a locally compact group $G$ on $H$,
and $K$ another non-zero Hilbert space. Then the commutative multiplicative unitary, associated to
the multiple $(\pi \otimes 1_K ,U\otimes 1_K)$ of $(\pi ,U)\;\!$, is the tensor product of $W_{G ,\pi ,U}$
with $1_{K \overline{\otimes} K}\;\!\! :$
\begin{equation*}
W_{G ,\pi \otimes 1_K , U\otimes 1_K} =W_{G ,\pi ,U} \boxtimes 1_{K \overline{\otimes} K}\;\! .
\end{equation*}
\end{prop}

\begin{proof}
Let $\varphi_1\;\! ,\psi_1\in B(H)_*$ and $\varphi_2\;\! ,\psi_2\in B(K)_*$ be arbitrary. Then
\smallskip

\hspace{0.9 mm}$\big( (\varphi_1\otimes \varphi_2)
\otimes (\psi_1\otimes \psi_2) \big) (W_{G ,\pi \otimes 1_K , U\otimes 1_K})$
\smallskip

$\!\!\!\!\! = (\psi_1\otimes \psi_2)\big( (\pi \otimes 1_K)\big( (\varphi_1\otimes \varphi_2) (U\otimes 1_K)\big) \big)$
\smallskip

$\!\!\!\!\! =(\psi_1\otimes \psi_2)\big( (\pi \otimes 1_K)\big( \varphi_1(U) \varphi_2(1_K) \big) \big)$
\smallskip

$\!\!\!\!\! =\varphi_2(1_K) \cdot (\psi_1\otimes \psi_2)\big( \pi \big(\varphi_1(U) \big) \otimes 1_K \big)$
\smallskip

$\!\!\!\!\! =\varphi_2(1_K) \cdot \psi_2(1_K) \cdot \psi_1\big( \pi \big( \varphi_1(U) \big) \big)$
\smallskip

$\!\!\!\!\! =(\varphi_1\otimes\psi_1) (W_{G ,\pi ,U})\;\! (\varphi_2\otimes\psi_2) (1_K\otimes 1_K)$
\smallskip

$\!\!\!\!\! =(\varphi_1\! \otimes\! \psi_1\! \otimes\! \varphi_2\! \otimes\! \psi_2) (W_{G ,\pi ,U} \otimes 1_K\otimes 1_K)$
\smallskip

$\!\!\!\!\! =(\varphi_1\! \otimes\! \varphi_2\! \otimes\! \psi_1\! \otimes\! \psi_2)
\big( (1_H\! \otimes\Sigma\otimes\! 1_K) (W_{G ,\pi ,U} \otimes 1_K\otimes 1_K)
(1_H\! \otimes\Sigma\otimes\! 1_K) \big)$
\smallskip

$\!\!\!\!\! =\big( (\varphi_1\otimes \varphi_2) \otimes (\psi_1\otimes \psi_2) \big)
(W_{G ,\pi ,U} \boxtimes 1_{K \overline{\otimes} K})\;\! .$

\end{proof}
\smallskip

\section{From commutative multiplicative unitaries to covariant pairs of representations}\label{multipl-cov}

Also in all this section $H$ will be a fixed non-zero (complex) Hilbert space.

We will show that the reasoning used in Theorem \ref{1.main} to recover the group $G$, together with
the covariant pair of representations $(\pi ,U)\;\!$, from the commutative multiplicative unitary
$W_{G ,\pi ,U}\;\!$, can be adapted to associate to an arbitrary commutative multiplicative unitary $W$
on $H\overline{\otimes}H$ a locally compact group $G_W$ and a covariant pair $(\pi_W ,U_W)$
of representations of it on $H$, such that $W=W_{G_W ,\pi_W ,U_W}\;\!$.

We notice that this idea is borrowed from the paper \cite{BS2} of Baaj and Skandalis.
Actually we follow their proof steps, but using different arguments  where tools depending
on the separability of $H$ were used.
\smallskip

\begin{defi}\label{Cstar}
Let $W$ be a multiplicative unitary on $H\overline{\otimes} H$. Theorem \ref{1.main}, (1) and (2) suggest
us to consider the operators
\begin{equation*}
L_{\varphi} :=(\varphi \otimes \iota_{B(H)} )(W)\in B(H)\;\! ,\qquad \varphi\in B(H)_*
\end{equation*}
and the $C^*$-subalgebra of $B(H)$ generated by them :
\begin{equation*}
C^*(W):=C^*\big( \{ L_{\varphi} ; \varphi\in B(H)_*\}\big) \subset B(H)\;\! .
\end{equation*}
\end{defi}

For $\varphi_1\;\! ,\varphi_2\in B(H)_*\;\!$, defining $\varphi_1 * \varphi_2\in B(H)_*$ by
\begin{equation}\label{convol}
(\varphi_1 * \varphi_2)(x):=(\varphi_1 \otimes \varphi_2)\big( W^* (1_H\otimes x)W\big) ,\qquad x\in B(H)\;\! ,
\end{equation}
we have $L_{\varphi_1} L_{\varphi_2} =L_{\varphi_1 * \varphi_2}$ (see \cite{BS1}, Proposition 1.4), so
$\{ L_{\varphi} ; \varphi\in B(H)_*\}$ is a multiplicative semigroup and its linear span is a subalgebra of $B(H)\;\!$.
This subalgebra is non-degenerate, that is the linear span of $\{ L_{\varphi} ; \varphi\in B(H)_*\} H$
is dense in $H$ (see \cite{BS1}, Proposition 1.4).
Indeed, if $\zeta\in H$ is orthogonal to $\{ L_{\varphi} ; \varphi\in B(H)_*\} H$, then we deduce successively
for all $\xi\;\! ,\xi' ,\eta\in H$
\begin{equation*}
\begin{split}
0=\;&(L_{\omega_{\xi ,\xi'}} \eta\;\! |\;\! \zeta )=\omega_{\eta ,\zeta}( L_{\omega_{\xi ,\xi'}})
=(\omega_{\xi ,\xi'}\! \otimes \omega_{\eta ,\zeta})(W)
=\big( W (\xi\otimes \eta) \big|\;\! \xi'\! \otimes \zeta \big) \\
=\;&\big( \xi\otimes \eta\;\! \big|\;\! W^* (\xi'\! \otimes \zeta ) \big) , \\
0=\;&W^* (\xi'\! \otimes \zeta )\Longleftrightarrow \xi'\! \otimes \zeta =0\;\! ,
\end{split}
\end{equation*}
hence $\zeta =0\;\!$.
Consequently, $C^*(W)$ is a non-degenerate $C^*$-subalgebra of $B(H)\;\!$.

Next, a multiplicative unitary $W$ on $H\overline{\otimes} H$ is commutative if and only if the $C^*$-algebra
$C^*(W)$ is commutative, as notified in \cite{BS1} after Definition 2.1.
More generally :

\begin{prop}\label{commut}
Let $W\in B(H\overline{\otimes} H)$ be arbitrary. Set
\begin{equation}\label{L}
L_{\varphi} :=(\varphi \otimes \iota_{B(H)} )(W)\in B(H)\;\! ,\qquad \varphi\in B(H)_*
\end{equation}
and consider the following statements $:$
\begin{itemize}
\item[\rm (i)] $W_{13}W_{23} =W_{23} W_{13}\;\! ,$
\item[\rm (ii)] $L_{\varphi_1} L_{\varphi_2} =L_{\varphi_2} L_{\varphi_1}\;\!,\qquad \varphi_1\;\! ,
\varphi_2\in B(H)_*\;\! ,$
\item[\rm (j)] $W_{13}W_{23}^* =W_{23}^* W_{13}\;\! ,$
\item[\rm (jj)] $L_{\varphi_1} L_{\varphi_2}^* =L_{\varphi_2}^* L_{\varphi_1}\;\!,\qquad \varphi_1\;\! ,
\varphi_2\in B(H)_*\;\! .$
\end{itemize}
Then {\rm (i)}$\Longleftrightarrow${\rm (ii)} and {\rm (j)}$\Longleftrightarrow${\rm (jj)}.

If $W$ is normal, then  {\rm (i)}$\Longleftrightarrow${\rm (ii)}$\Longleftrightarrow
${\rm (j)}$\Longleftrightarrow${\rm (jj)}. In particular, then {\rm (i)} is equivalent with the
commutativity of $C^*\big( \{ L_{\varphi} ; \varphi\in B(H)_*\}\big)$.
\end{prop}

\begin{proof}
For every $\varphi_1\;\! ,\varphi_2\;\! ,\psi \in B(H)_*$ we have
\begin{equation*}
\begin{split}
\psi (L_{\varphi_1} L_{\varphi_2}) =\;&
\psi \Big( (\varphi_1 \otimes \iota_{B(H)} )(W) (\varphi_2 \otimes \iota_{B(H)} )(W) \Big) \\
=\;&(\varphi_1 \otimes \varphi_2 \otimes \psi )(W_{13}W_{23})\;\! , \\
\psi (L_{\varphi_2} L_{\varphi_1}) =\;&
\psi \Big( (\varphi_2 \otimes \iota_{B(H)} )(W) (\varphi_1 \otimes \iota_{B(H)} )(W) \Big) \\
=\;&(\varphi_1 \otimes \varphi_2 \otimes \psi )(W_{23}W_{13})\;\! .
\end{split}
\end{equation*}
Consequently
\begin{equation*}
\psi (L_{\varphi_1} L_{\varphi_2}) =\psi (L_{\varphi_2} L_{\varphi_1})\;\! ,\quad
\varphi_1\;\! ,\varphi_2\;\! ,\psi \in B(H)_*
\end{equation*}
is equivalent to
\begin{equation*}
(\varphi_1 \otimes \varphi_2 \otimes \psi )(W_{13}W_{23}) =
(\varphi_1 \otimes \varphi_2 \otimes \psi )(W_{23}W_{13})\;\! ,\quad
\varphi_1\;\! ,\varphi_2\;\! ,\psi \in B(H)_*\;\! ,
\end{equation*}
what is (i)$\Longleftrightarrow$(ii).
\smallskip

For the proof of (j)$\Longleftrightarrow$(jj) we need a formula like (\ref{L})
for $L_{\varphi}^{\;\! *}\;\!$. For every $\varphi\;\! ,\psi\in B(H)_*$ we have
\begin{equation*}
\begin{split}
\psi (L_{\varphi}^{\;\! *})=\;&\overline{\psi^*(L_{\varphi})} =\overline{(\varphi\otimes \psi^* )(W)}
=(\varphi^*\otimes \psi )(W^*) \\
=\;&\psi\big( (\varphi^* \otimes \iota_{B(H)} )(W^*)\big) .
\end{split}
\end{equation*}
Thus
\begin{equation}\label{L*}
L_{\varphi}^{\;\! *} :=(\varphi^* \otimes \iota_{B(H)} )(W^*)\in B(H)\;\! ,\qquad \varphi\in B(H)_*\;\! .
\end{equation}

Now, using (\ref{L}) and (\ref{L*}), we deduce for every $\varphi_1\;\! ,\varphi_2\;\! ,\psi \in B(H)_*\;\! :$
\begin{equation*}
\begin{split}
\psi (L_{\varphi_1} L_{\varphi_2}^{\;\! *}) =\;&
\psi \Big( (\varphi_1 \otimes \iota_{B(H)} )(W) (\varphi_2^{\;\! *} \otimes \iota_{B(H)} )(W^*) \Big) \\
=\;&(\varphi_1 \otimes \varphi_2^{\;\! *} \otimes \psi )(W_{13}W_{23}^{\;\! *})\;\! , \\
\psi (L_{\varphi_2}^{\;\! *} L_{\varphi_1}) =\;&
\psi \Big( (\varphi_2^{\;\! *} \otimes \iota_{B(H)} )(W^*) (\varphi_1 \otimes \iota_{B(H)} )(W) \Big) \\
=\;&(\varphi_1 \otimes \varphi_2^{\;\! *} \otimes \psi )(W_{23}^{\;\! *}W_{13})\;\! .
\end{split}
\end{equation*}
It follows that $L_{\varphi_1} L_{\varphi_2}^{\;\! *} =L_{\varphi_2}^{\;\! *} L_{\varphi_1}$ for
every $\varphi_1\;\! ,\varphi_2 \in B(H)_*$ is equivalent to $W_{13}W_{23}^{\;\! *} =
W_{23}^{\;\! *}W_{13}$ and this is exactly (j)$\Longleftrightarrow$(jj).
\smallskip

Finally, if $W$ is normal, then also $W_{23}$ is normal and (i)$\Longleftrightarrow$(j)
follows by applying the Fuglede-Putnam-Rosenblum Theorem (see e.g. \cite{Rud}, Theorem 12.16).

\end{proof}

\begin{defi}\label{Gelfand}
Let $W$ be a commutative multiplicative unitary on $H\overline{\otimes} H$.
Theorem \ref{1.main}, (1), (2) and (3) suggest us to consider $:$
\begin{itemize}
\item the Gelfand spectrum $G_W$ of the commutative $C^*$-algebra $C^*(W)\;\! ;$
\item the inverse $\pi_W$ of the Gelfand representation of $C^*(W)\;\!$, which is
a non-degenerate $*$-representation $C_0(G)\longrightarrow C^*(W)\subset B(H)\;\! ;$
\item the operators $U_{W ,t}\in B(H)\;\! ,t\in G_W\;\!$, defined by the equalities
\begin{equation}\label{U}
\varphi (U_{W ,t})= t\;\! (L_{\varphi})\;\! ,\qquad \varphi\in B(H)_*\;\! ;
\end{equation}
$U_W$ will denote the mapping $G_W\ni t\longmapsto U_{W ,t}\in B(H)\;\! .$
\end{itemize}
\end{defi}

With $W$ a commutative multiplicative unitary on $H\overline{\otimes} H$ and
$U_W$ defined as above, we have
\begin{equation}\label{W-in}
W\in R\big(\{ U_{W ,t}\;\! ; t\in G_W\}\big)\;\!  \overline{\otimes}\;\! C^*(W)''\;\! .
\end{equation}
By the Slice Mappings Theorem (see e.g. \cite{KR}, Exercise 12.4.36 (v)), (\ref{W-in}) follows
once we prove that
\begin{align}
&(\iota_{B(H)} \otimes \psi )(W)\in R\big(\{ U_{W ,t}\;\! ; t\in G_W\}\big)\;\! ,\quad \psi\in B(H)_*\;\! , \label{first} \\
&(\varphi \otimes \iota_{B(H)})(W)\in C^*(W)''\;\! ,\hspace{2.1 cm} \varphi\in B(H)_*\;\! . \label{second} 
\end{align}
For the proof of (\ref{first}) we use the Hahn-Banach theorem :
Let $\varphi\in B(H)_*$ be such that $\varphi (U_{W ,t})=0$ for every $t\in G_W\;\!$.
Then (\ref{U}) implies that $t (L_{\varphi})=0$ for all $t\in G_W\;\!$, hence $L_{\varphi}=0\;\!$.
Consequently
\begin{equation*}
\varphi \big( (\iota_{B(H)} \otimes \psi )(W)\big) =\psi \big( (\varphi \otimes \iota_{B(H)})(W)\big)
=\psi (L_{\varphi})=0\;\! .
\end{equation*}
On the other hand, (\ref{second}) is trivial, because the $C^*$-algebra $C^*(W)$ is generated
by the operators $L_{\varphi}=(\varphi \otimes \iota_{B(H)})(W)\;\!$, $\varphi\in B(H)_*\;\!$,
hence it contains all these operators.
\smallskip

For $W$ a commutative multiplicative unitary on $H\overline{\otimes} H$, and $U_W$ as
defined above, the following counterpart of (\ref{switch}) holds true :
\begin{equation}\label{co-switch} 
W (U_{W ,t}\otimes U_{W ,t}) =(1_H\otimes U_{W ,t})\;\! W\;\! ,\qquad t\in G_W\;\! .
\end{equation}
Indeed, we have for every $\varphi_1\;\! ,\varphi_2\in B(H)_*\;\!$:
\begin{equation*}
\begin{split}
(\varphi_1 \otimes \varphi_2) (U_{W ,t}\otimes U_{W ,t}) = \;&\varphi_1 (U_{W ,t})\;\! \varphi_2 (U_{W ,t})
\overset{\rm (\ref{U})}{=} t\;\! (L_{\varphi_1} L_{\varphi_2}) \\
=\;& t\;\! (L_{\varphi_1 *\varphi_2}) \overset{\rm (\ref{U})}{=} (\varphi_1 *\varphi_2) (U_{W ,t}) \\
\overset{\rm (\ref{convol})}{=}& (\varphi_1 \otimes \varphi_2)\big( W^* (1_H\otimes U_{W ,t})W\big) .
\end{split}
\end{equation*}
(\ref{co-switch}) implies
\begin{equation*}\;\! 
U_{W ,t} L_{\varphi} =L_{\varphi (\;\!\cdot\;\! U_{W ,t})} U_{W ,t}\;\! ,\qquad t\in G_W\;\! ,\;\! \varphi\in B(H)_*
\end{equation*}
(see \cite{BS2}, (2)). More generally :

\begin{prop}\label{equiv}
Let $W\in B(H\overline{\otimes} H)\!$ and $T\in B(H)\!$ be arbitrary. Set
\begin{equation}
L_{\varphi} :=(\varphi \otimes \iota_{B(H)} )(W)\in B(H)\;\! ,\qquad \varphi\in B(H)_*\;\! . \tag{\ref{L}}
\end{equation}
Then the following statements are equivalent $:$
\begin{itemize}
\item[\rm (i)] $W (T\otimes T) =(1_H\otimes T)\;\! W\;\! ,$
\item[\rm (ii)] $T L_{\varphi} =L_{\varphi (\;\!\cdot\;\! T)} T\;\!,\qquad \varphi\in B(H)_*\;\! .$
\end{itemize}
\end{prop}

\begin{proof}
(i) implies for every $\varphi\in B(H)_*\;\!$:
\begin{equation*}
\begin{split}
T L_{\varphi} =\;&T\;\! (\varphi \otimes \iota_{B(H})(W) =(\varphi \otimes \iota_{B(H})
\big( (1_H\! \otimes T) W\big) \\
\overset{\rm (i)}{=}\;& (\varphi \otimes \iota_{B(H}) \big( W (T\otimes T) \big)
= \big(\varphi (\;\!\cdot\;\! T) \otimes \iota_{B(H}\big) \big( W (1_H \otimes T) \big) \\
=\;& \big(\varphi (\;\!\cdot\;\! T) \otimes \iota_{B(H}\big) (W)\;\! T =L_{\varphi (\;\!\cdot\;\! T)} T .
\end{split}
\end{equation*}

Let us now assume (ii). Then we have for every $\varphi_1\;\! ,\varphi_2\in B(H)_*\;\!$:
\medskip

\noindent\hspace{8.4 mm}$(\varphi_1 \otimes \varphi_2)\big( W (T\otimes T) \big) =
\big(\varphi_1 (\;\!\cdot\;\! T) \otimes \varphi_2\big) \big( W (1_H\otimes T) \big)$
\smallskip

\noindent\hspace{4.94 cm}$=
\varphi_2 \Big( \big(\varphi_1 (\;\!\cdot\;\! T) \otimes \iota_{B(H)}\big) \big( W (1_H\otimes T) \big) \Big)$
\smallskip

\noindent\hspace{4.94 cm}$=
\varphi_2 \Big( \big(\varphi_1 (\;\!\cdot\;\! T) \otimes \iota_{B(H)}\big) (W)\;\! T \Big)$
\smallskip

\noindent\hspace{4.94 cm}$=
\varphi_2 \big( L_{\varphi_1 (\;\!\cdot\;\! T)}\;\! T\big)\overset{\rm (ii)}{=} \varphi_2 \big( T L_{\varphi_1}\big)$
\medskip

\noindent\hspace{4.94 cm}$=
\varphi_2 \big( T\;\! (\varphi_1 \otimes \iota_{B(H)} ) (W) \big)$
\smallskip

\noindent\hspace{4.94 cm}$=
\varphi_2 \Big( (\varphi_1 \otimes \iota_{B(H)} ) \big( (1_H \otimes T)\;\! W\big) \Big)$
\smallskip

\noindent\hspace{4.94 cm}$=
(\varphi_1 \otimes \varphi_2) \big( (1_H \otimes T)\;\! W\big)\;\! .$

\end{proof}

\begin{coro}\label{gamma}
Let $W$ be a commutative multiplicative unitary on $H\overline{\otimes} H$.
Then
\begin{itemize}
\item[(1)] $\Gamma_W:=\{\;\! 0\neq T\in B(H)\;\! ; W (T\otimes T) =(1_H\otimes T)\;\! W\}$ is a
closed subgroup of the topological group $U(H)$ of all unitaries on $H$.
\item[(2)] The topological group $\Gamma_W$ is locally compact.
\item[(3)] For each $T\in \Gamma_W$ we have
\begin{equation}\label{aut}
T L_{\varphi} T^* =L_{\varphi (\;\!\cdot\;\! T)}\;\! ,\qquad \varphi\in B(H)_*\;\! ,
\end{equation}
hence the restriction of ${\rm Ad}\;\! (T) : B(H)\ni x\longmapsto T x T^*\in B(H)$ to $C^*(W)$
is a $*$-automorphism of $C^*(W)\;\!$.
\end{itemize}
\end{coro}


\begin{proof}
Since $\Gamma_W:=\{\;\! 0\neq T\in B(H)\;\! ;\;\! W (T\otimes T) W^*= 1_H\otimes T\;\! \}\;\!$, it is
easy to see that $T_1\;\! ,T_2\in \Gamma_W\;\! , T_1\;\! T_2\neq 0
\Longrightarrow T_1\;\! T_2\in \Gamma_W$
and $T\in \Gamma_W\Longrightarrow T^*\in \Gamma_W\;\!$.

According to Proposition \ref{equiv}, we have
\begin{equation}\label{given}
T L_{\varphi} =L_{\varphi (\;\!\cdot\;\! T)} T\;\!,\qquad T\in \Gamma_W\;\! ,\;\! \varphi\in B(H)_*\;\! .
\end{equation}
Since $C^*(W)$ is commutative, the operators $L_{\varphi}$ are normal and thus we can
apply the Fuglede-Putnam-Rosenblum Theorem (see e.g. \cite{Rud}, Theorem 12.16),
deducing
\begin{equation}\label{FPR}
\begin{split}
T (L_{\varphi})^* =(L_{\varphi (\;\!\cdot\;\! T)})^* T
\Longleftrightarrow\;& L_{\varphi} T^*=T^* L_{\varphi (\;\!\cdot\;\! T)}\;\!, \\
&T\in \Gamma_W\;\! ,\;\! \varphi\in B(H)_*\;\! .
\end{split}
\end{equation}

It follows for every $T\in \Gamma_W$ :
\begin{equation*}
T^* T L_{\varphi}\overset{\rm (\ref{given})}{=} T^*L_{\varphi (\;\!\cdot\;\! T)} T
\overset{\rm (\ref{FPR})}{=} L_{\varphi} T^*T\;\! ,\qquad \varphi\in B(H)_*
\end{equation*}
and, by the Fuglede-Putnam-Rosenblum Theorem,
\begin{equation*}
T^* T (L_{\varphi})^* =(L_{\varphi})^* T^*T\;\! ,\qquad \varphi\in B(H)_*\;\! .
\end{equation*}
Consequently $T^*T\in \Gamma_W$ belongs to the commutant $C^*(W)'\;\!$.
Since $T\in \Gamma_W\Longrightarrow T^*\in \Gamma_W\;\!$, also $T\;\! T^*\in \Gamma_W$
belongs to $C^*(W)'\;\!$.

Now, if $S\in \Gamma_W$ belongs to $C^*(W)'\;\!$, then, taking into account
(\ref{W-in}), we have
\begin{equation*}
S\otimes S=W^* (1_H\otimes S) W =W^*W (1_H\otimes S) =1_H\otimes S
\end{equation*}
Since $S\neq 0\;\!$, it follows that $S=1_H\;\!$.

For each $T\in \Gamma_W\;\!$, we can apply the above statement to $S=T^*T$
and to $S=T\;\! T^*$, deducing that $T$ is unitary.
In particular, for every $T_1\;\! ,T_2\in \Gamma_W$ we have $T_1\;\! T_2\neq 0\;\!$,
hence $T_1\;\! T_2\in \Gamma_W\;\!$.
Since $1_H\in \Gamma_W$ and $T\in \Gamma_W\Longrightarrow T^*\in \Gamma_W\;\!$,
$\Gamma_W$ is a subgroup of $U(H)\;\!$.

Let us denote
\smallskip

\centerline{$\Gamma_0:=\Gamma_W\cup \{ 0_H\} =
\{\;\! T\in B(H)\;\! ; W (T\otimes T) =(1_H\otimes T)\;\! W\}\;\! .$}
\medskip

\noindent $\Gamma_0$ is $wo$-closed and contained in $U(H)\cup\{ 0_H\}\;\!$,
hence in the closed unit ball of $B(H)\;\!$. Consequently it is $wo$-compact.

It follows that $\Gamma_W=\Gamma_0\cap U(H)$ is a closed subset of $U(H)\;\!$,
hence a closed subgroup of $U(H)\;\!$.
It follows also that $\Gamma_W=\Gamma_0\setminus \{ 0\}$ is locally $wo$-compact
and, being a subset of $U(H)\;\!$, on which the topologies $so$ and $wo$ coincide,
also locally $so$-compact.
Summing up, (1) and (2) are verified.
\smallskip

For (3), let $T\in \Gamma_W$ be arbitrary. Since $T$ is unitary, (\ref{given}) yields
(\ref{aut}). Taking into account that ${\rm Ad}\;\! (T)$ is a $*$-automorphism of $B(H)$
and $C^(W)$ is the $C^*$-subalgebra generated by $\{ L_{\varphi} ; \varphi\in B(H)_*\}\;\!$,
we get ${\rm Ad}\;\! (T) \big( C^*(W)\big)\subset C^*(W)\;\!$.
Since also $T^*$ belongs to $\Gamma_W\;\!$, we can replace in the above inclusion
$T$ by $T^*$, obtaining
\medskip

\centerline{${\rm Ad}\;\! (T^*) \big( C^*(W)\big)\subset C^*(W)\Longleftrightarrow
C^*(W)\subset {\rm Ad}\;\! (T) \big( C^*(W)\big) .$}
\medskip

\noindent Consequently, ${\rm Ad}\;\! (T) \big( C^*(W)\big) =C^*(W)\;\!$.

\end{proof}

Next we show that $\Gamma_W$ is canonically homeomorphic to $G_W$ and thus the
topological group structure of $\Gamma_W$ can be transfered  onto $G_W\;\!$.

\begin{prop}\label{U_t}
Let $W$ be a commutative multiplicative unitary on $H\overline{\otimes} H$.
Then
\begin{itemize}
\item[(1)] $\Gamma_W:=\{\;\! 0\neq T\in B(H)\;\! ; W (T\otimes T) =(1_H\otimes T)\;\! W\}$ is
equal to $\{ U_{W ,\;\! t}\;\! ; t\in G_W\}\;\!$.
\item[(2)] $G_W\ni t\longmapsto U_{W ,\;\! t}\in \Gamma_W$ is a homeomorphism.
\item[(3)] For $t_1\;\! t_2\in G_W\;\!$, defining $t_1\cdot t_2\in G_W$ by
\begin{equation*}
(t_1\cdot t_2) (x):=t_1 (U_{W ,\;\! t_2}\;\! x\;\! U_{W ,\;\! t_2}^{\;\! *})\;\! ,\qquad x\in C^*(W)\;\! ,
\end{equation*}
we have $U_{W ,\;\! t_1\cdot t_2} =U_{W ,\;\! t_1} U_{W ,\;\! t_2}\;\!$.

\noindent Let $t_0\in G_W$ be such that $U_{W ,\;\! t_0}=1_H\in\Gamma_W\;\!$.
For $t\in G_W\;\!$, defining $t^{-1}\in G_W$ by
\begin{equation*}
t^{-1} (x):=t_0\;\! (U_{W ,\;\! t}^{\;\! *}\;\! x\;\! U_{W ,\;\! t})\;\! ,\qquad x\in C^*(W)\;\! ,
\end{equation*}
we have $U_{W ,\;\! t^{-1}} =U_{W ,\;\! t}^{\;\! *}\;\!$, hence $t\cdot t^{-1} =t^{-1}\cdot t=t_0\;\!$.

\noindent $G_W\;\!$, endowed with the operation
\smallskip

\centerline{$G_W\times G_W\ni (t_1\;\! ,t_2)\longmapsto t_1\cdot t_2\in G_W\;\! ,$}
\smallskip

\noindent is a locally compact topological group with $t_0$ as neutral element,
and $G_W\ni t\longmapsto U_{W ,\;\! t}\in \Gamma_W$ is a topological group isomorphism.
\end{itemize}
\end{prop}

\begin{proof}
Let $t\in G_W$ be arbitrary. Then $U_{W ,\;\! t}\neq 0\;\!$. Indeed, otherwise we would
have
\smallskip

\centerline{$t (L_{\varphi}) =\varphi (U_{W ,\;\! t}) =0\;\! ,\qquad \varphi\in B(H)_*\;\! ,$}
\medskip

\noindent contradicting that $t$ is a non-zero $*$-homomorphism $C^*(W)\longrightarrow \mathbb{C}\;\!$.
By (\ref{co-switch}) we infer that $U_{W ,\, t}\in \Gamma_W\;\!$.
\smallskip

Concerning the inverse inclusion, first we show that $1_H\in\Gamma_W$ belongs to
$\{ U_{W ,\, t} ; t\in G_W\}\;\!$.

For $t\in G_W\;\!$, we consider the character
\smallskip

\centerline{$t_0 : C^*(W)\ni x\longmapsto t\;\! (U_{W ,t}^{\;\! *} x\;\! U_{W ,t})\;\! .$}
\smallskip

\noindent By the way, $t_0$ does not depend on the choice of $t\;\!$. Indeed, for $s\in G_W\;\!$,
the characters
\medskip

\centerline{$C^*(W)\ni x\longmapsto t\;\! (U_{W ,t}^{\;\! *} x\;\! U_{W ,t})\text{ and }
C^*(W)\ni x\longmapsto s\;\! (U_{W ,s}^{\;\! *} x\;\! U_{W ,s})$}
\smallskip

\noindent are equal at every $L_{\varphi}\;\!$, $\varphi\in B(H)_*\;\!$, hence everywhere :
\begin{equation}\label{pre-t_0}
t\;\! (U_{W ,t}^{\;\! *} L_{\varphi}\;\! U_{W ,t}) \overset{\rm (\ref{aut})}{=}t (L_{\varphi (\;\!\cdot\;\! U_{W ,t}^*})
\overset{\rm (\ref{U})}{=}\varphi (U_{W ,t}\;\! U_{W ,t}^*) =\varphi (1_H)\;\! ,
\end{equation}
and, similarly, $s\;\! (U_{W ,s}^{\;\! *} L_{\varphi}\;\! U_{W ,s}) =\varphi (1_H)\;\!$.
(\ref{pre-t_0}) yields also $U_{W ,t_0} =1_H\;\!$:
\begin{equation*}
\varphi (U_{W ,t_0})\overset{\rm (\ref{U})}{=}t_0\;\! (L_{\varphi}) =t\;\! (U_{W ,t}^{\;\! *} L_{\varphi}\;\! U_{W ,t})
\overset{\rm (\ref{pre-t_0})}{=} \varphi (1_H)\;\! ,\qquad \varphi\in B(H)_*\;\! .
\end{equation*}
Thus $1_H =U_{W ,t_0}\in \{ U_{W ,\, t} ; t\in G_W\}\;\!$.
\smallskip

Let next $T\in \Gamma_W$ be arbitrary. With $t_0\in G_W$ as before, we consider the character
\begin{equation*}
t : C^*(W)\ni x\longmapsto t_0 ( T x T^*)\;\! .
\end{equation*}
For every $\varphi\in B(H)_*$ we have
\begin{equation*}
\varphi (U_{W ,t})\overset{\rm (\ref{U})}{=} t\;\! (L_{\varphi}) =t_0 ( T L_{\varphi} T^*)
\overset{\rm (\ref{aut})}{=}t_0 (L_{\varphi (\;\!\cdot\;\! T)} )\overset{\rm (\ref{U})}{=}
\varphi (U_{W ,t_0} T) =\varphi (T)\;\! ,
\end{equation*}
hence $U_{W ,t}=T$.
This finishes the proof of (1).
\smallskip

Now we pass to the proof of (2).

(1) implies the surjectivity of $\Phi : G_W\ni t\longmapsto U_{W ,\;\! t}\in \Gamma_W$.
$\Phi$ is also injective. Indeed, if $t_1\;\! ,t_2\in G_W$ are such that $U_{W ,\;\! t_1}=U_{W ,\;\! t_2}\;\!$,
then
\begin{equation*}
t_1 (L_{\varphi}) \overset{\rm (\ref{U})}{=}\varphi (U_{W ,\;\! t_1}) =\varphi (U_{W ,\;\! t_2})
\overset{\rm (\ref{U})}{=} t_2 (L_{\varphi})\;\! ,\qquad \varphi\in B(H)_*\;\! ,
\end{equation*}
and, since the $C^*$-algebra $C^*(W)$ is generated by $\{ U_{W ,\, t} ; t\in G_W\}\;\!$,
it follows that the characters $t_1$ and $t_2$ are equal.

Since the topology of the character space $G_W$ is the weak${}^*$ topology,
$G_W\ni t\longrightarrow \varphi (U_{W ,\, t}) \overset{\rm (\ref{U})}{=} t\;\! (L_{\varphi})$
is continuous for every $\varphi\in B(H)_*$
Thus $\Phi$ is continuous with respect to the $wo$ topology on $\Gamma_W\;\!$.
If $G_W$ is compact, it follows that $\Phi$ is a homeomorphism.
We will assume in the sequel that $G_W$ is not compact.

Let $\Phi_0$ denote the extension of $\Phi$ to the one-point compactification $G_W\sqcup \{ \infty\}$
of $G_W\;\!$, by setting $\Phi_0(\infty ):=0_H\;\!$. Thus we get a bijection
\smallskip

\centerline{$\Phi_0 : G_W\sqcup \{ \infty\} \longrightarrow \Gamma_W\cup \{ 0_H\}\;\! .$}
\smallskip

\noindent $\Phi_0$ is continuous with respect to the $wo$ topology on $\Gamma_W\cup \{ 0_H\}\;\!$:
it is continuous at every point of $\Gamma_W$ because $\Phi$ is continuous, and the continuity
at $\infty$ follows because the Gelfand tranform $\widehat{L_{\varphi}}$ of every $L_{\varphi}\;\!$,
$\varphi\in B(H)_*\;\!$, belongs to $C_0(G_W)$ and therefore, for every $\varphi\in B(H)_*$ and
$\varepsilon >0\;\!$, there exists a compact set $K_{\varphi ,\;\!\varepsilon}\subset G_W$ such that
\smallskip

\centerline{$t\in G_W\! \setminus K_{\varphi ,\;\!\varepsilon}\Longrightarrow \big|\varphi \big(\Phi_o(t)\big)\big|
=\big|\varphi \big( U_{W ,\;\! t}\big)\big| \overset{\rm (\ref{U})}{=} \big|\;\! t\;\! (L_{\varphi})\big|
=\big| \widehat{L_{\varphi}}(t)\big| <\varepsilon\;\! .$}
\smallskip

\noindent $G_W\sqcup \{ \infty\}$ being compact, it follows that $\Phi_0$ is a homeomorphism.
In particular, it restriction to $G_W$ is a homeomorphism onto its range $\Gamma_W\;\!$:
$\Phi =\Phi_0 \lceil_{G_W} : G_W\longrightarrow \Gamma_W$ is a homeomorphism.
\smallskip

Concerning (3), we have for every $\varphi\in B(H)_*$
\begin{equation*}
\begin{split}
\varphi (U_{W ,\;\! t_1\cdot t_2}) \overset{\rm (\ref{U})}{=}&  (t_1\cdot t_2)(L_{\varphi})
=t_1 (U_{W ,\;\! t_2}\;\! L_{\varphi}\;\! U_{W ,\;\! t_2}^{\;\! *}) \overset{\rm (\ref{aut})}{=}
t_1 (L_{\varphi (\;\!\cdot\;\! U_{W ,\;\! t_2})}) \\
\overset{\rm (\ref{U})}{=}& \varphi ( U_{W ,\;\! t_1} U_{W ,\;\! t_2} )\;\! , \\
\varphi (U_{W ,\;\! t^{-1}}) \overset{\rm (\ref{U})}{=}& t^{-1} (L_{\varphi})
=t_0\;\! (U_{W ,\;\! t}^{\;\! *}\;\! L_{\varphi}\;\! U_{W ,\;\! t}) \overset{\rm (\ref{aut})}{=}
t_0 (L_{\varphi (\;\!\cdot\;\! U_{W ,\;\! t}^{\;\! *})} ) \\
\overset{\rm (\ref{U})}{=}& \varphi ( U_{W ,\;\! t_0} U_{W ,\;\! t}^{\;\! *} ) =\varphi (U_{W ,\;\! t}^{\;\! *} )\;\! ,
\end{split}
\end{equation*}
hence
\begin{equation*}
U_{W ,\;\! t_1\cdot t_2}=U_{W ,\;\! t_1} U_{W ,\;\! t_2}\text{ and }U_{W ,\;\! t^{-1}} =U_{W ,\;\! t}^{\;\! *}\;\! .
\end{equation*}
In other words, $\Phi (t_1\cdot t_2)=\Phi (t_1) \Phi (t_2)$ and $\Phi (t^{-1})=\Phi (t)^* =\Phi (t)^{-1}$.

Thus the group operation $\Gamma_W\times \Gamma_W\ni (T_1 ,T_2)\longmapsto T_1 T_2\in\Gamma_W$
is transfered by $\Phi$ in $G_W\times G_W\ni (t_1\;\! ,t_2)\longmapsto t_1\cdot t_2\in G_W\;\!$.
Since $\Gamma_W$ is, by Corollary \ref{gamma}, a locally compact group and $\Phi$ is a homeomorphim,
it follows that the operation $\Gamma_W\times \Gamma_W\ni (T_1 ,T_2)\longmapsto T_1 T_2\in\Gamma_W$
makes $G_W$ a locally compact group, with respect to which $\Phi$ is a topological group isomorphism.

\end{proof}

The next theorem is the second main result of the paper, it is an inverse to Theorem \ref{1.main}.

\begin{theo}\label{2.main}
For each commutative multiplicative unitary $W\!$ on $H\overline{\otimes} H$,
there are a locally compact group $G_W\!$ and a covariant pair of representations
$(\pi_W , U_W)$ of it on $H$, such that $W=W_{G_W ,\pi_W ,U_W}\;\! :$
\begin{itemize}
\item[\rm (1)] $G_W$ is the Gelfand spectrum of the commutative $C^*$-algebra
\begin{equation*}\qquad
C^*(W):=C^*\big( \{ (\varphi \otimes \iota_{B(H)} )(W)\;\! ;\;\! \varphi\in B(H)_*\}\big) \subset B(H)\;\! ;
\end{equation*}
\item[\rm (2)] $\pi_W$ is the inverse of the Gelfand representtion of $C^*(W)\;\! ;$
\item[\rm (3)] the operators $U_{W ,t}\in B(H)\;\! ,\;\! t\in G_W\;\! ,$ are defined by
\begin{equation*}\qquad
\varphi (U_{W ,t}) := t\;\! \big( (\varphi \otimes \iota_{B(H)} )(W) \big)\;\! ,\qquad \varphi\in B(H)_*\;\! ;
\end{equation*}
\item[\rm (4)] the group operation on $G_W$ is defined by
\begin{equation*}\qquad
(t_1\cdot t_2) (x) := t_1 (U_{W ,\;\! t_2} x\;\! U_{W ,\;\! t_2}^{\;\! *})\;\! ,\qquad t_1\;\! ,t_2\in G_W\;\! ,
x\in C^*(W)\;\! .
\end{equation*}
\end{itemize}
On the other hand, the triple $(G_W ,\pi_W ,U_W)$ is unique up to a topological group isomorphism $:$
for a locally compact group $G$ and a covariant pair of representations $(\pi ,U)$ of it on $H$
we have $W=W_{G ,\pi ,U}$ if and only if there exists a topological group isomorphism
$\theta : G_W\longrightarrow G$ such that
\begin{equation}\label{unique}
\begin{split}
U_{W ,\;\! t} =\;& U_{\theta (t)}\;\! ,\hspace{18.6 mm} t\in G_W\;\! , \\
\pi (f) =\;& \pi_W (f\circ \theta)\;\! ,\qquad f\in C_0(G)\;\! .
\end{split}
\end{equation}
Moreover, in this case $\{ U_{W ,\;\! t} ; t\in G_W \} =\{ U_{t'} ; t'\in G\}$ is equal to
\begin{equation*}
\{ 0\neq T\in B(H) ; W (T \otimes T) = (1_H \otimes T) W\}\;\! .
\end{equation*}
\end{theo}

\begin{proof}
Let $C^*(W)$ be defined as in Definition \ref{Cstar}. Let further $G_W$ and
$U_{W ,t}\;\! ,t\in G_W\;\! ,$ be defined as in Definition \ref{Gelfand}.
By Corollary \ref{gamma} and Proposition \ref{U_t} :
\begin{itemize}
\item Each ${\rm Ad} (U_{W ,t}) \lceil_{C^*(W)}\;\! , t\in G_W$, is a $*$-automorphism of $C^*(W)\;\!$;
\item $G_W$, endowed with the operation
\begin{equation}\label{prod}
\quad G_W\times G_W\ni (t_1\;\! ,t_2)\longmapsto t_1\cdot t_2 :=
t_1 (U_{W ,\;\! t_2} \cdot\;\! U_{W ,\;\! t_2}^{\;\! *})
\in G_W
\end{equation}
becomes a locally compact group;
\item $G_W\ni t\longmapsto U_{W ,\;\! t}$ is an $so$-continuous unitary representation of $G_W$
on $H$.
\end{itemize}
Let $\pi_W : C_0(G_W)\longrightarrow C^*(W)\subset B(H)$ be the inverse of the Gelfand
representation of the commutative $C^*$-algebra $C^*(W)\;\!$. It is a faithful, non-degenerate
$*$-representation of $C_0(G_W)$ on $H$.
For $f\in C_0(G_W)$ and $s\in G_W\;\!$, $f$ is the Gelfand transform of $\pi_W(f)\;\!$,
hence the value of the character $s$ at $\pi_W(f)$ is equal to the value of $f$ at $s\;\!$:
\begin{equation}\label{Gelfand_2}
s \big( \pi_W(f) \big) = f(s)\;\! ,\qquad f\in C^*(G_W)\;\! ,s\in G_W\;\! .
\end{equation}

$(\pi_W , U_W )$ is a covariant pair of representations of $G_W$ on $H$. Indeed,
if $f\in C_0(G_W)$ and $t\in G_W\;\!$, then we have for every $s\in G_W\;\!$:
\begin{equation*}
s \big( \pi_W \big( f(\;\! \cdot\;\! t)\big) \big)\! \overset{\rm (\ref{Gelfand_2})}{=}\! f(s \cdot t)\!
\overset{\rm (\ref{Gelfand_2})}{=} (s \cdot t) \big( \pi_W(f) \big)\!
\overset{\rm (\ref{prod})}{=}\! s \big( U_{W ,\;\! t}\;\! \pi_W(f)\;\! U_{W ,\;\! t}^{\;\! *}\big)\;\! .
\end{equation*}
In other words, $\pi_W \big( f(\;\! \cdot\;\! t)\big)$ and $U_{W ,\;\! t}\;\!  \pi_W(f)U_{W ,\;\! t}^{\;\! *}$
have equal Gelfand transforms. Consequently
\begin{equation*}
f(\;\! \cdot\;\! t) =U_{W ,\;\! t}\;\!  \pi_W(f)U_{W ,\;\! t}^{\;\! *}\;\! ,\qquad f\in C_0(G_W)\;\! , t\in G_W\;\! .
\end{equation*}

According to Theorem \ref{1.main}, we have for every $\varphi\;\! ,\psi\in B(H)_*\;\! :$
\begin{equation*}
(\varphi \otimes \psi )(W_{G_W ,\pi_W ,U_W}) \overset{\rm (\ref{def.W1})}{=}
\psi \big( \pi_W \big( \varphi (U_W)\big) \big)
\end{equation*}
Since $\varphi (U_W)$ is
$G_W\ni t\longmapsto \varphi (U_{W ,t})\! \overset{\rm (\ref{U})}{=}\!
t\;\! \big( \varphi \otimes \iota_{B(H)} \big) (W)\;\!$, and thus
$\pi_W \big( \varphi (U_W)\big) = \big( \varphi \otimes \iota_{B(H)} \big) (W)\;\!$,
we obtain
\begin{equation*}
(\varphi \otimes \psi )(W_{G_W ,\pi_W ,U_W}) =\psi \big(  \big( \varphi \otimes \iota_{B(H)} \big) (W) \big)
= (\varphi \otimes \psi ) (W)\;\! .
\end{equation*}
Consequenly $W_{G_W ,\pi_W ,U_W} =W$. 
\smallskip

Now let $G$ be a locally compact group, and $(\pi ,U)$ a covariant pair of representations
of it on $H$.
\smallskip

Assuming (\ref{unique}), for each $\varphi\in B(H)_*$ we have, by Proposition \ref{varphi(U)} (i),
$\varphi (U)\in C_0(G)\;\!$, hence
$\pi\big( \varphi (U) \big)\! \overset{\rm (\ref{unique})}{=}\! \pi_W\big( \varphi (U)\circ \theta \big)$.
Since $\varphi (U)\circ \theta$ is the \\ function
$G_W\ni t\longmapsto \varphi \big( U_{\theta (t)} \big)\! \overset{\rm (\ref{unique})}{=}\! \varphi (U_{W ,t})\;\!$,
that is $ \varphi (U_W)\;\!$, it follows the equality $\pi\big( \varphi (U) =\pi_W \big( \varphi (U_W) \big)$.
Thus, for every $\varphi\;\! ,\psi\in B(H)_*\;\!$,
\begin{equation*}
\begin{split}
(\varphi \otimes \psi )(W_{G ,\pi ,U}) \overset{\rm (\ref{def.W1})}{=}\;& \psi \big( \pi \big( \varphi (U)\big) \big) \\
=\;&  \psi \big( \pi_W \big( \varphi (U_W)\big) \big)
\overset{\rm (\ref{def.W1})}{=} (\varphi \otimes \psi )(W_{G_W ,\pi_W ,U_W})\;\! .
\end{split}
\end{equation*}
Consequently, $W_{G ,\pi ,U} = W_{G_W ,\pi_W ,U_W} =W$.
\smallskip

Conversely, let us assume that $W_{G ,\pi ,U}=W=W_{G_W ,\pi_W ,U_W}\;\!$.

Then, by Theorem \ref{1.main} (1),
\begin{equation}\label{two-ends}
\begin{split}
\pi_W \big( C_0(G_W)\big) =\;& C^*(W_{G_W ,\pi_W ,U_W}) \\
=\;& C^*\big( \{ (\varphi \otimes \iota_{B(H)} )(W)\;\! ;\;\! \varphi\in B(H)_*\}\big) \\
=\;& C^*(W_{G ,\pi ,U}) \\
=\;& \pi \big( C_0(G)\big) .
\end{split}
\end{equation}
Therefore $\pi_W^{-1}\circ\;\! \pi : C_0(G)\longrightarrow C_0(G_W)$ is a well-defined
$*$-isomorphism.
For each $t\in G_W\;\!$, $C_0(G)\ni f\longmapsto \big( (\pi_W^{-1}\circ\;\! \pi )(f) \big) (t)$
is a character of $C_0(G)\;\!$, so there exists a unique $\theta (t)\in G$ satisfying
\begin{equation}\label{theta}
\big( (\pi_W^{-1}\circ\;\! \pi )(f) \big) (t) = f\big(\theta (t) \big) ,\qquad f\in C_0(G)\;\! .
\end{equation}
Clearly, (\ref{theta}) defines a homeomorphism $\theta : G_W\longrightarrow G$.
According to (\ref{theta}), the functions $(\pi_W^{-1}\circ\;\! \pi )(f)\;\! , f\circ \theta \in C_0(G_W)$
take the same value at each $t\in G_W\;\!$, hence they are equal. In other words,
\begin{equation}\label{unique2}
\pi (f) =\pi_W (f\circ \theta )\;\! ,\qquad f\in C_0(G)\;\! .
\end{equation}
%

On the other hand,
\begin{equation}\label{unique1}
U_{W ,\;\! t} = U_{\theta (t)}\;\! ,\qquad t\in G_W
\end{equation}
follows once we prove that, for every $t\in G_W$ and $\varphi\in B(H)_*\;\!$, we have
\begin{equation}\label{unique2-local}
\varphi\;\! (U_{W ,\;\! t}) = \varphi\;\! (U_{\theta (t)})\;\! .
\end{equation}
For, first of all we notice that, according to (\ref{two-ends}), there are $f_W\! \in C_0(G_W)$
and $f\in C_(G)$ such that
\begin{equation}\label{two-ends_2}
\pi_W (f_W) = (\varphi \otimes \iota_{B(H)} )(W) = \pi (f)\;\! .
\end{equation}
Using Theorem \ref{2.main} (3), we obtain
\begin{equation}\label{unique2-local_1}
\begin{split}
\varphi\;\! (U_{W ,\;\! t}) =\;& t\;\! \big( (\varphi \otimes \iota_{B(H)} )(W) \big)\!
\overset{\rm (\ref{two-ends_2})}{=}\! t\;\! \big( \pi_W (f_W) \big)\! \\
\overset{\rm (\ref{Gelfand_2})}{=}\,&\! f_W(t)\!
\overset{\rm (\ref{two-ends_2})}{=}\! \big( (\pi_W^{-1}\circ\;\! \pi )(f) \big) (t)\!
\overset{\rm (\ref{theta})}{=}\! f\big(\theta (t) \big)\;\! .
\end{split}
\end{equation}
On the other hand, using (1) and (3) in Theorem \ref{1.main}, we deduce
\begin{equation}\label{unique2-local_2}
f\big(\theta (t) \big)\! \overset{\rm by (1)}{=}\!\! \chi_{\substack{{}\\ \theta (t)}} \big( \pi (f) \big)
= \chi_{\substack{{}\\ \theta (t)}} \big( (\varphi \otimes \iota_{B(H)} )(W_{G ,\pi ,U}) \big)\!
\overset{\rm by (3)}{=}\!\!  \varphi\;\! (U_{\theta (t)})\;\! .
\end{equation}
Now, (\ref{unique2-local_1}) and (\ref{unique2-local_2}) yield (\ref{unique2-local}).

Since (\ref{unique1}) together with (\ref{unique2}) is (\ref{unique}), it remains only to show
that the homeomorphism $\theta : G_W\longrightarrow G$ is also a group isomorphism.
But this is an immediate consequence of (\ref{unique1}) : for $t_1\;\! ,t_2\in G_W$ we have
\begin{equation*}
U_{\theta (t_1 t_2)}\! \overset{\rm (\ref{unique1})}{=}\! U_{W ,\;\! t_1 t_2} =
U_{W ,\;\! t_1} U_{W ,\;\! t_2}\! \overset{\rm (\ref{unique1})}{=}\! U_{\theta (t_1)} U_{\theta (t_2)}
=U_{\theta (t_1)\;\! \theta (t_2)}
\end{equation*}
and by the injectivity of the unitary representation $U$ (see Corollary \ref{unit.gr.}) we infer that
$\theta (t_1 t_2) = \theta (t_1)\;\! \theta (t_2)\;\!$.
\smallskip

Finally, (\ref{unique1}) implies $\{ U_{W ,\;\! t} ; t\in G_W \} =\{ U_{t'} ; t'\in G\}$ and the
equality $\{ U_{W ,\;\! t} ; t\in G_W \} =\{ 0\neq T\in B(H) ; W (T \otimes T) = (1_H \otimes T) W\}$
follows by Proposition \ref{U_t} (1).

\end{proof}

\begin{rema}\label{T}
Theorem \ref{2.main} yields an operator theoretical proof for \cite{Tak}, Theorem VII.3.9,
without making use of the Fourier algebra $A(G)$ of P. Eymard.
The statement of \cite{Tak}, Theorem VII.3.9 is :
\smallskip

{\it Let $G$ be a locally compact group, endowed with a right Haar measure ${\rm d}t\;\!$,
and let $(U_G)_t$ denote the right translation operator with $t\in G$ on $L^2(G)\;\!$. Then,
for $0\neq T\in B\big( L^2(G) \big)$, are equivalent $:$
\begin{itemize}
\item[{\rm (i)}] $W_G^{\:\! *} \big( 1_{L^2(G)} \otimes T\big) W_G = T\otimes T\;\! ,$
\item[{\rm (ii)}] $T= (U_G)_t$ for some $t\in G .{\phantom{\text{\Huge x}}}$
\end{itemize}
}
\smallskip

It is an immediate consequence of the last statement in Theorem \ref{2.main}, once we
show that $W_G = W_{G , \pi_G , U_G}\;\!$. But this follows by an easy computation :
for every $\xi ,\eta ,\xi' ,\eta'\in L^2(G)$ we have
\medskip

\noindent\hspace{1 mm}$\big( W_{G , \pi_G , U_G} (\xi \otimes \xi' ) \big|\;\! \eta \otimes \eta') \big)
= ( \omega_{\xi ,\eta } \otimes \omega_{\xi' ,\eta' } ) (W_{G , \pi_G , U_G} )$
\smallskip

\noindent\hspace{4.95 cm}$\overset{\rm (\ref{def.W1})}{=}
\;\! \omega_{\xi' ,\eta' } \big( \pi_G \big( ( \omega_{\xi ,\eta } (U_G ) \big) \big)$
\smallskip

\noindent\hspace{4.97 cm}$\displaystyle = \int\limits_G\!\! \big( \omega_{\xi ,\eta } (U_G ) \big) (t)\;\! \xi'(t)\;\!
\overline{\eta'(t)}\;\! {\rm d} t$
\smallskip

\noindent\hspace{4.97 cm}$\displaystyle = \int\limits_G\!\! \big( (U_G)_t\;\! \xi\;\! \big|\;\! \eta \big)\;\!
\xi'(t)\;\! \overline{\eta'(t)}\;\! {\rm d} t$
\smallskip

\noindent\hspace{4.97 cm}$\displaystyle = \int\limits_G\!\! \Big( \int\limits_G\! \xi (s t)\;\!
\overline{\eta (s)}\;\! {\rm d} s \Big)\;\! \xi'(t)\;\! \overline{\eta'(t)}\;\! {\rm d} t$
\smallskip

\noindent\hspace{4.97 cm}$\displaystyle = \int\limits_G\!\! \int\limits_G\! (\xi \otimes \xi' ) (s t ,t)\;\!
\overline{(\eta \otimes \eta') (s ,t)}\;\! {\rm d} s\;\! {\rm d} t$
\smallskip

\noindent\hspace{4.97 cm}$\displaystyle = \int\limits_G\!\! \int\limits_G\!\!
\big( W_G (\xi \otimes \xi' ) \big) (s ,t)\;\! \overline{(\eta \otimes \eta') (s ,t)}\;\! {\rm d} s\;\! {\rm d} t$
\smallskip

\noindent\hspace{4.97 cm}$= \big( W_G (\xi \otimes \xi' ) \big|\;\! \eta \otimes \eta') \big)\;\! .$

\end{rema}
\smallskip

\section{Conclusion and comments}\label{concl}

Let $H$ be a non-zero (complex) Hilbert space. If $G_1\;\! ,G_2$ are locally compact  groups
and $(\pi_j\;\! ,U_j)$ is a covariant pair of representations of $G_j$ on $H , j=1\;\! ,2\;\! ,$
then we will say that the pairs $(\pi_1\;\! ,U_1)$ and $(\pi_2\;\! ,U_2)$
are {\it isomorphic} if for some topological group isomorphism $\theta : G_1\longrightarrow G_2$
we have
\begin{equation*}
\begin{split}
(U_1)_{t_1} =\;& (U_2)_{\theta(t_1)}\;\! ,\hspace{1.15 cm} t_1\in G_1\;\! , \\
\pi_2(f_2) =\;&\pi_1 (f_2\circ\theta )\;\! ,\qquad f_2\in C_0(G_2)\;\! .
\end{split}
\end{equation*}

Theorems \ref{1.main} and \ref{2.main} yield clearly :

\begin{theo}\label{corresp}
For $H\!$ a non-zero complex Hilbert space, there exists an one-to-one correspondence
between the commutative multiplicative \\ unitaries $W\!$ on $H\overline{\otimes} H$ and the
isomorphism classes of covariant pairs \\ $(\pi\;\! ,U)$ of representations of locally compact
groups $G$ on $H$ such that
\begin{itemize}
\item to a commutative multiplicative unitary $W\!$ on $H\overline{\otimes} H$ corresponds
the isomorphism class of the covariant pair $(\pi_W\;\! ,U_W)$ of \\
representations on $H\!$ of the locally compact group $G_W$ $($with \\
$G_W\;\!$, $\pi_W\;\!$, $U_W$ as defined in Theorem {\rm \ref{2.main}}$)$,
\item to the isomorphism class of some covariant pair $(\pi\;\! ,U)$ of \\
representations on $H$ of a locally compact group $G$ corresponds 
the commutative multiplicative unitary $W_{G ,\pi ,U}$ on $H\overline{\otimes} H$ $($with
$W_{G ,\pi ,U}$ defined as in Theorem {\rm \ref{1.main}}$)$.
\end{itemize}
\end{theo}

\noindent\hspace{12.33 cm}$\square$
\smallskip

The unitary equivalence of  commutative multiplicative unitaries can be characterized
in terms of the corresponding isomorphism classes of covariant pairs of representations
of locally compact groups :

\begin{theo}\label{descr.equiv}
For $j=1\;\! ,2\;\! ,$ let
\begin{itemize}
\item $H_j$ be a non-zero complex Hilbert space,
\item $W_j$ a commutative multiplicative unitary on $H_j\overline{\otimes} H_j\;\! ,$
\item $(\pi_j\;\! ,U_j)$ a covariant pair of representations on $H_j$ of some \\
locally compact group $G_j\;\! ,$
\end{itemize}
such that the isomorphism class of $(\pi_j\;\! ,U_j)$ corresponds to $W_j$ as
stated in Theorem {\rm \ref{corresp}}.
Then $W_1$ and $W_2$ are unitarily equivalent if and only if there exist
\begin{itemize}
\item a topological group isomorphism $\theta : G_1\longrightarrow G_2$ and
\item a unitary $U : H_1\longrightarrow H_2$
\end{itemize}
such that
\begin{equation}\label{iso+unit}
\begin{split}
U (U_1)_{t_1} =\;& (U_2)_{\theta (t_1)} U\;\! ,\hspace{1.15 cm} t_1\in G_1\;\! , \\
\pi_2 (f_2) U =\;& U \pi_1(f_2\circ\theta )\;\! ,\qquad f_2\in C_0(G_2)\;\! .
\end{split}
\end{equation}
\end{theo}

\begin{proof}
{\bf For the if part :}
Assume that $\theta\;\! ,U$ are such that (\ref{iso+unit}) holds true.

Let $\varphi_1\;\! ,\psi_1\in B(H_1)_*$ be arbitrary. Set
\medskip

\centerline{$\varphi_2 :=\varphi_1(U^*\;\!\cdot\;\! U)\;\!$,
$\psi_2 :=\psi_1(U^*\;\!\cdot\;\! U)\;\! .$}
\medskip

\noindent For every $t_1\in G_1$ we have
\begin{equation*}
\begin{split}
\big( \varphi_1(U_1)\big) (t_1) =\;& \varphi_1\big( (U_1)_{t_1}\big)
\overset{\rm (\ref{iso+unit})}{=} \varphi_1\big( U^*(U_2)_{\theta (t_1)} U\big)
=\varphi_2\big( (U_2)_{\theta (t_1)}\big) \\
=\;& \big( \varphi_2(U_2)\big) \big( \theta (t_1)\big) =\big( \varphi_2(U_2)\circ\theta\big) (t_1)\;\! ,
\end{split}
\end{equation*}
so $\varphi_1(U_1) =\varphi_2(U_2)\circ\theta$ and consequently
\begin{equation}\label{1-2}
\pi_1\big( \varphi_1(U_1)\big) =\pi_1\big( \varphi_2(U_2)\circ\theta \big)
\overset{\rm (\ref{iso+unit})}{=} U^*\pi_2\big( \varphi_2(U_2)\big) U\;\! .
\end{equation}
We obtain
\begin{equation*}
\begin{split}
(\varphi_1\otimes \psi_1)(W_{G_1.\pi_1,U_1}) =\;&\psi_1\big( \pi_1\big( \varphi_1(U_1)\big) \big)
\overset{\rm (\ref{1-2})}{=} \psi_1\big( U^* \pi_2\big( \varphi_2(U_2)\big) U\big) \\
=\;& \psi_2\big( \pi_2\big( \varphi_2(U_2)\big) \big)
=(\varphi_2\otimes \psi_2)(W_{G_2.\pi_2,U_2}) \\
=\;& (\varphi_1\otimes \psi_1)\big( (U\otimes U)^* W_{G_2.\pi_2,U_2} (U\otimes U)\big)\;\! .
\end{split}
\end{equation*}
Since $\varphi_1\;\! ,\psi_1\in B(H_1)_*$ were arbitrary, we conclude that
\medskip

\centerline{$W_{G_1.\pi_1,U_1} = (U\otimes U)^* W_{G_2.\pi_2,U_2} (U\otimes U)\;\! ,$}
\medskip

\noindent hence $W_1=W_{G_1.\pi_1,U_1}$ and $W_2=W_{G_2.\pi_2,U_2}$ are
unitarily equivalent multiplicative unitaries.
\smallskip

{\bf For the only if part :}
Assume that for some unitary $U : H_1\longrightarrow H_2$ we have
\begin{equation}\label{U2}
(U\! \otimes U) W_1 =W_2\;\! (U\! \otimes U)\;\! .
\end{equation}

Recall that, according to Corollary \ref{gamma},
\medskip

\centerline{$\Gamma_{W_j} :=\{\;\! 0\neq T\in B(H_j)\;\! ; W_j (T\otimes T) =(1_{H_j}\otimes T)\;\! W_j\}\;\! ,
\quad j=1\;\! ,2\;\! ,$}
\medskip

\noindent is a closed subgroup of the topological group of all unitaries on $H_j\;\!$. \\
(\ref{U2}) yields $\Gamma_{W_2} =U\;\! \Gamma_{W_1} U^*$,
so ${\rm Ad}(U) : \Gamma_{W_1}\ni T_1\longmapsto U T_1 U^*\in \Gamma_{W_2}$
is a well defined topological group isomorphism.

On the other hand, by Proposition \ref{U_t}, the mappings
\smallskip

\centerline{$U_{W_j} : G_{W_j}\ni s_j\longmapsto U_{W_j ,s_j}\in \Gamma_{W_j}\;\! ,
\quad j=1\;\! ,2$}
\medskip

\noindent are topological group isomorphisms. Therefore
\medskip

\centerline{$\theta_0 :=(U_{W_2})^{-1}\! \circ {\rm Ad}(U)\circ U_{W_1} : G_{W_1}\longrightarrow G_{W_2}$}
\medskip

\noindent is a topological group isomorphism and we have
\begin{equation}\label{equiv1}
U U_{W_1 ,s_1} U^* = U_{W_2 ,\;\! \theta_0 (s_1)} \Longleftrightarrow
U U_{W_1 ,s_1} = U_{W_2 ,\;\! \theta_0 (s_1)} U
\end{equation}
for all $s_1\in G_{W_1}\;\!$.

Next we prove, for every $g_2\in C_0(G_{W_2})\;\!$,
\begin{equation}\label{equiv2}
\pi_{W_2}(g_2)\;\! U =U \pi_{W_1}(g_2\circ \theta_0 )\;\! .
\end{equation}
For, taking into account Proposition \ref{varphi(U)} (ii), it is enough to prove (\ref{equiv2})
for every $g_2=\varphi (U_{W_2})\;\! ,\varphi\in B(H_2)_*\;\!$, that is
\begin{equation*}
\pi_{W_2}( \varphi (U_{W_2}) ) =U \pi_{W_1}\big( \varphi (U_{W_2}) \circ \theta_0 \big) U^*
\end{equation*}
for all $\varphi\in B(H_2)_*\;\!$. This follows by the following computation :
\begin{equation*}
\begin{split}
\pi_{W_2}( \varphi (U_{W_2}) ) \overset{\rm (\ref{def.W2})}{=}\,&
(\varphi \otimes \iota_{B(H_2)} )(W_2) \\
\overset{\rm (\ref{U2})}{=}&
(\varphi \otimes \iota_{B(H_2)} )\big( (U\! \otimes U) W_1 (U^*\! \otimes U^*) \big) \\
=\;& {\rm Ad} (U) \Big( \big( \varphi (U\;\!\cdot\;\! U^*) \otimes \iota_{B(H_1)} \big) (W_1) \Big) \\
\overset{\rm (\ref{def.W2})}{=}\,&
{\rm Ad} (U) \Big( \pi_{W_1}\big( \varphi (U\;\!\cdot\;\! U^*) (U_{W_1}) \big) \Big) \\
\overset{\rm (\ref{equiv1})}{=}&
U \pi_{W_1} \big( \varphi (U_{W_2}) \circ \theta_0 \big) U^* .
\end{split}
\end{equation*}

Finally, according to Theorem \ref{corresp} (actually by Theorem \ref{2.main}),
there exist topological group isomorphisms
$\theta_j : G_{W_j}\longrightarrow G_j\;\! , j=1\;\! ,2\;\! ,$ such that
\begin{equation}\label{equiv3}
\begin{split}
U_{W_j ,\;\! t_j} =\;& (U_j)_{\theta_j (t_j)}\;\! ,\hspace{18.6 mm} t_j\in G_{W_j}\;\! , \\
\pi_j (f_j) =\;& \pi_{W_j} (f_j\circ \theta_j)\;\! ,\qquad f_j\in C_0(G_j)\;\! .
\end{split}
\end{equation}
Then $\theta :=\theta_2\circ \theta_0\circ \theta_1^{-1} : G_1\longrightarrow G_2$
is a topological group isomorphism and we have, for every $t_1\in G_1\;\!$,
\begin{equation*}
U (U_1)_{t_1}\! \overset{\rm (\ref{equiv3})}{=}\!
U U_{W_1 ,\;\! \theta_1^{-1}(t_1)}\! \overset{\rm (\ref{equiv1})}{=}\!
U_{W_2 ,\;\! \theta_0\big( \theta_1^{-1}(t_1) \big)} U\!
\overset{\rm (\ref{equiv3})}{=}\! (U_2)_{\theta (t_1)} U\;\! ,
\end{equation*}
while, for every $f_2\in C_0(G_2)\;\!$,
\begin{equation*}
\pi_2(f_2)\;\! U\! \overset{\rm (\ref{equiv3})}{=}\! \pi_{W_2} (f_2\circ \theta_2)\;\! U\!
\overset{\rm (\ref{equiv2})}{=}\! U \pi_{W_1}(f_2\circ \theta_2\circ \theta_0 )\!
\overset{\rm (\ref{equiv3})}{=}\! U \pi_1(f_2\circ \theta )\;\! .
\end{equation*}

\end{proof}

As a corollary of the above theorems (and of the classical Stone-von Neumann-Mackey Theorem)
we obtain a generalization of the result of S. Baaj and G. Skandalis \cite{BS1}, Th\'eor\`em 2.2
(see also \cite{BS2}, Th\'eor\`eme 1.1) by removing the separability condition on the Hilbert space.

\begin{coro}
Let $H\!$ be a non-zero complex Hilbert space, and $W\!$ a \\
commutative multiplicative unitary on $H\overline{\otimes} H\;\! .$
Then there are a locally compact group $G\;\! ($unique up to a topological group isomorphism$)$
and a Hilbert space $K\!$ such that $W\!$ is unitarily equivalent to the tensor product
$W_G\boxtimes 1_{K\overline{\otimes} K}\;\!$.
\end{coro}

\begin{proof}
According to Theorem \ref{corresp}, there exist a locally compact group $G$
$($unique up to a topological group isomorphism$)$ and covariant pair $(\pi\;\! ,U)$
of representations of $G$ on $H$, such that $W=W_{G ,\pi ,U}\;\!$.
\smallskip

Applying now the Stone-von Neumann-Mackey Theorem (see e.g. \cite{Ros}, Theorem 3.1
or \cite{SK}, Theorem 10.6 on page 291),
there exists a Hilbert space $K$ such that the covariant pair $(\pi\;\! ,U)$ is unitarily equivalent
to the multiple $(\pi_G\otimes 1_K\;\! ,U_G\otimes 1_K)$ of the standard covariant pair
$(\pi_G\;\! ,U_G)$ of representations of $G$ on $L^2(G)\;\!$.
\smallskip

Next, by Proposition \ref{mult)}, $W_{G ,\pi_G \otimes 1_K , U_G\otimes 1_K}\! =
W_{G ,\pi_G ,U_G} \boxtimes 1_{K \overline{\otimes} K}\;\! ,$ and, as proved in Remark \ref{T},
we have also $W_{G ,\pi_G ,U_G} =W_G\;\!$.
Consequently, $W_{G ,\pi_G \otimes 1_K , U_G\otimes 1_K}\! =W_G\boxtimes 1_{K \overline{\otimes} K}\;\!$.
\smallskip

Since the covariant pairs $(\pi\;\! ,U)$ and $(\pi_G\;\! ,U_G)$ of representations of $G$
are unitarily equivalent,
applying Theorem \ref{descr.equiv} we conclude the unitary equivalence of $W_{G ,\pi ,U} =W$ and
$W_{G ,\pi_G \otimes 1_K , U_G\otimes 1_K}\! =W_G\boxtimes 1_{K \overline{\otimes} K}\;\!$.

\end{proof}

\smallskip

\bibliography{refs}{}
\bibliographystyle{smfplain}
\bigskip

\end{document}